\documentclass[11pt,a4paper,reqno]{amsart}
\usepackage{amsmath,amssymb,amsthm,mathtools}
\usepackage[margin=2.8cm]{geometry}
\usepackage{hyperref}
\usepackage{enumitem}
\numberwithin{equation}{section}
\usepackage{booktabs}
\usepackage{tikz}
\usetikzlibrary{intersections}

\newtheorem{theorem}{Theorem}[section]
\newtheorem*{theoremA}{Theorem A}
\newtheorem*{theoremB}{Theorem B}
\newtheorem{proposition}[theorem]{Proposition}
\newtheorem{lemma}[theorem]{Lemma}
\newtheorem{corollary}[theorem]{Corollary}
\theoremstyle{definition}
\newtheorem{definition}[theorem]{Definition}
\newtheorem{setup}[theorem]{Setup}
\newtheorem{fact}[theorem]{Fact}
\newtheorem{notation}[theorem]{Notation}
\theoremstyle{remark}
\newtheorem{remark}[theorem]{Remark}

\newcommand{\kk}{\Bbbk}
\newcommand{\m}{\mathfrak m}
\newcommand{\fa}{\mathfrak a}
\newcommand{\fb}{\mathfrak b}
\newcommand{\n}{\mathfrak n}
\newcommand{\OO}{\mathcal O}
\newcommand{\II}{\mathcal I}
\newcommand{\JJ}{\mathcal J}
\newcommand{\Ass}{\operatorname{Ass}}
\newcommand{\Frac}{\operatorname{Frac}}
\newcommand{\NS}{\operatorname{NS}}
\newcommand{\Pic}{\operatorname{Pic}}
\newcommand{\sat}{\mathrm{sat}}
\renewcommand{\lg}{\ell}
\newcommand{\eHK}{e_{\mathrm{HK}}}
\newcommand{\egHK}{e_{\mathrm{gHK}}}
\DeclareMathOperator{\HK}{HK}
\DeclareMathOperator{\gHK}{gHK}
\newcommand{\Hm}[1]{H^{#1}_{\m}}
\newcommand{\frob}[1]{^{[#1]}}
\newcommand{\one}{\mathbf 1}

\title{Irrational Hilbert--Kunz multiplicities from abelian surfaces}

\author{Alessio Caminata}
\address{Dipartimento di Matematica, Universit\`a di Genova, via Dodecaneso 35, 16146 Genova, Italy}
\email{alessio.caminata@unige.it}


\begin{document}

\begin{abstract}
We study the Hilbert--Kunz multiplicity of ideals in section rings of abelian surfaces. Using Mumford's index theorem, we compute exactly the generalized Hilbert--Kunz function of certain non-primary ideals and the Hilbert--Kunz function of associated $\mathfrak m$-primary ideals, and we show that the corresponding multiplicities are irrational in many cases. In particular, we obtain an explicit local domain over $\mathbb F_2$ with Hilbert--Kunz multiplicity $38+\frac59\sqrt5$, and an F-split section ring over $\mathbb F_5$ with an $\mathfrak m$-primary ideal of Hilbert--Kunz multiplicity $80+\frac{17}{36}\sqrt{17}$.
\end{abstract}

\maketitle

%======================================================================
\section{Introduction}\label{sec:intro}

Let $(R,\m)$ be a Noetherian local ring of characteristic $p>0$ and dimension $d$, and let $I$ be an $\m$-primary ideal of $R$. For $q=p^e$, let $I\frob q$ be the ideal generated by the $q$-th powers of the elements of $I$. The \emph{Hilbert--Kunz function} $\HK(I,q)=\lg(R/I\frob q)$ was first investigated by Kunz \cite{Kun69,Kun76}, who showed that it characterizes regularity. Monsky \cite{Mon83} proved that $\HK(I,q)=\eHK(I)\,q^d+O(q^{d-1})$ for a positive real number $\eHK(I)$, the \emph{Hilbert--Kunz multiplicity} of $I$. Even though the Hilbert--Kunz multiplicity has been studied intensively over the last decades, it is typically very hard to compute, and it is known only for specific classes of rings. In all these cases it turns out to be a rational number. This is the case, for instance, for monomial ideals and binomial hypersurfaces \cite{Kun76,Con96}, diagonal hypersurfaces \cite{HM93}, normal toric rings \cite{Eto02,Bru05}, quotient singularities \cite{WY}, plane cubics \cite{BC97,Mon97}, full flag varieties and elliptic curves \cite{FT03}, $2\times2$ determinantal rings \cite{MS13}, and standard graded normal domains of dimension two \cite{Bre06,Tri05}.

The question of whether the Hilbert--Kunz multiplicity is always a rational number goes back to Monsky. In \cite{Mon08}, Monsky made a precise conjecture on the Hilbert--Kunz functions of the rings $\mathbb F_2[[x,y,z]]/(h^j)$, where $h=x^3+y^3+xyz$, and showed that it implies that a certain hypersurface of dimension $4$ has irrational Hilbert--Kunz multiplicity. Assuming the same conjecture, he later showed that some Hilbert--Kunz multiplicities are algebraic of degree $2$ over $\mathbb Q$ \cite{Mon09a}, and that transcendental Hilbert--Kunz multiplicities exist \cite{Mon09b}. The question was settled by Brenner \cite{Bre13}, who proved that irrational Hilbert--Kunz multiplicities exist, and more recently Das, Landsittel and Pham \cite{DLP} proved that Hilbert--Kunz multiplicities can even be transcendental. In both constructions the irrational value arises from the geometry of a projective surface: a smooth quartic K3 surface in \cite{Bre13}, and an unnodal Enriques surface in \cite{DLP}. However, the rings and ideals realizing these values are not explicit. While this paper was being completed, Truong \cite{tru26} proved Monsky's conjecture.

A key ingredient in Brenner's and Das, Landsittel and Pham's constructions is the \emph{generalized Hilbert--Kunz multiplicity}. If $I$ is not $\m$-primary, then $R/I\frob q$ does not have finite length, but its zeroth local cohomology $\Hm0(R/I\frob q)$ does, and one considers
\[
\egHK(I)=\limsup_{e\to\infty}\frac{\lg\bigl(\Hm0(R/I\frob q)\bigr)}{q^d}.
\]
This invariant was introduced by Epstein and Yao \cite{EY17} and studied by Dao and Smirnov \cite{DS20}; it coincides with $\eHK(I)$ when $I$ is $\m$-primary. Explicit computations of the generalized Hilbert--Kunz function and multiplicity are rare; among the results in this direction, see \cite{DW16,BC18,BGV21,Vra16,Asg15,Hun14,DL25}. In \cite{Bre13} and \cite{DLP}, one first produces a non-primary ideal with irrational, respectively transcendental, generalized Hilbert--Kunz multiplicity, and then passes to $\m$-primary ideals.

In this article we give a different, geometric source of explicit irrational Hilbert--Kunz multiplicities, which works in every positive characteristic and produces several quadratic fields of values, using abelian surfaces. Let $X$ be an abelian surface, $L$ an ample divisor, and $D$ an effective divisor on $X$. Two features of abelian surfaces make all the computations possible. First, there are no curves of negative self-intersection on $X$. Second, by Mumford's index theorem, the cohomology of every line bundle $N$ with $N^2\neq0$ is concentrated in a single degree, and it is therefore determined by the two numbers $N^2$ and $N\cdot L$. Consequently, all the cohomology that we need is governed by the binary quadratic form
\[
\chi(xL+yD)=\tfrac12\bigl(L^2 x^2+2(L\cdot D) xy+D^2 y^2\bigr),
\]
and the irrationality comes from its discriminant $\delta$. Our main result is the following.

\begin{theoremA}[see Theorem~\ref{thm:main}]
Let $X$ be an abelian surface over an algebraically closed field $\kk$ of characteristic $p>0$, let $L$ be a very ample and projectively normal line bundle on $X$ with section ring $S$, and let $D\ne0$ be an effective divisor on $X$ such that $L-D$ is ample. Put $\lambda=L^2$, $\mu=L\cdot D$, $\nu=D^2$, and assume that $\delta=\mu^2-\lambda\nu$ is not a perfect square. Let $a\in S_1$ with $\operatorname{div}(a)=D+D'$ for an effective divisor $D'$, let $b\in S_2$ be a general section vanishing on $D'$, and let $z_1,z_2\in S_1$ be general. Then
\[
\egHK(a,b)=\frac{2\,\delta^{3/2}}{3\lambda^2}
\qquad\text{and}\qquad
\eHK(a,b,z_1,z_2^k)=k(\lambda-\mu)+\mu+\nu+\frac{4\,\delta^{3/2}}{3\lambda^2}\quad\text{for every }k\ge4,
\]
and both numbers are irrational. Moreover, if $I=(a,b,z_1,z_2^k)$ and $\Lambda=\kk+I\subseteq S$, then the local domain $\Lambda_I$ satisfies $\eHK(\Lambda_I)=\eHK(I)$.
\end{theoremA}

In fact, we compute the generalized Hilbert--Kunz function of $(a,b)$ and the Hilbert--Kunz function of $(a,b,z_1,z_2^k)$ exactly, for every $q=p^e$ (Theorems~\ref{thm:gHK} and~\ref{thm:HK}). The starting point is the observation that the saturation of the ideal $(a^q,b^q)$ is given by the global sections of an ideal sheaf $\II_q$ on $X$, which defines the curve $qD'$ together with a finite scheme supported on $D\cap G$, where $G$ is the residual divisor of $D'$ in $\operatorname{div}(b)$. The defect between the sections of $\II_q$ and the ideal $(a^q,b^q)$ is the first cohomology of a line bundle of the form $jL-qD$, which Mumford's theorem computes; summing over all degrees produces a Riemann sum of a quadratic polynomial between the two irrational roots of $\chi(tL-D)$, whence the irrational value $2\delta^{3/2}/(3\lambda^2)$. To pass to an $\m$-primary ideal we cut with the linear form $z_1$ and with a power $z_2^k$ of a second linear form, one at a time. Each step is controlled by a graded version of a lemma of Vraciu \cite{Vra16}, together with the fact that the local cohomology modules involved live in explicit ranges of degrees.

Theorem~A applies to many pairs $(L,D)$ on many abelian surfaces, and it produces irrational Hilbert--Kunz multiplicities in $\mathbb Q(\sqrt\delta)$ for several values of $\delta$. In Section~\ref{sec:examples} we make it completely explicit in two cases, where all data are defined over a prime field.

\begin{theoremB}[see Theorems~\ref{thm:ex1} and~\ref{thm:ex3}]
\leavevmode
\begin{enumerate}[label=(\alph*)]
\item Let $E\subseteq\mathbb P^2_{\mathbb F_2}$ be the Fermat cubic and $S$ the section ring of $\OO(1,1)$ on $E\times E$, a quotient of $\mathbb F_2[s_{ij}:0\le i,j\le2]$. For the explicit forms $a,b,z_1,z_2$ of \eqref{eq:forms1}, the ideal $I=(a,b,z_1,z_2^3)$ satisfies
\[
\eHK(I)=38+\frac59\sqrt5,
\]
and so does the local domain $(\mathbb F_2+I)_I$.
\item Let $E_1$ and $E_2$ be the elliptic curves $y^2=x^3+x$ and $y^2=x^3-4x$ over $\mathbb F_5$, and $S$ the section ring of $\OO(2,1)$ on $E_1\times E_2$. Then $S$ is an F-split normal domain, and for the explicit forms $a,b,z_1,z_2$ of \eqref{eq:forms3}, the ideal $I=(a,b,z_1,z_2^3)$ satisfies
\[
\eHK(I)=80+\frac{17}{36}\sqrt{17},
\]
and so does the local domain $(\mathbb F_5+I)_I$.
\end{enumerate}
\end{theoremB}

The same method applied to other surfaces or polarizations gives other irrational values. For instance, on the square of the Fermat cubic with $L=\OO(1,2)$ one obtains Hilbert--Kunz multiplicities in $\mathbb Q(\sqrt2)$ (Remark~\ref{rem:sqrt2}).

\subsection{Comparison with previous work}
Our construction is inspired by the work of Brenner \cite{Bre13}, and the irrationality has the same source: a binary quadratic form with non-square discriminant, given by the intersection form on a rank-two sublattice of the N\'eron--Severi group of a surface. However, there are several differences. In \cite{Bre13}, the irrational generalized Hilbert--Kunz multiplicity is obtained through syzygy bundles and their Frobenius pull-backs on a quartic K3 surface, and the passage to finite length modules and $\m$-primary ideals uses results of Dao and Smirnov \cite{DS20}. In \cite{DLP}, Das, Landsittel and Pham work with unnodal Enriques surfaces over an uncountable algebraically closed field of characteristic $p>2$, and pass from the generalized to the ordinary Hilbert--Kunz multiplicity through an inductive reduction of Vraciu \cite{Vra16}, where the auxiliary elements are chosen by a prime avoidance argument. In both cases the resulting $\m$-primary ideals are not explicit.

On an abelian surface, every line bundle that occurs in our computations is nondegenerate, and its cohomology is computed by Mumford's theorem; in particular, no syzygy bundle and no Frobenius pull-back of a vector bundle appears. This allows us to perform the passage to $\m$-primary ideals by hand, with two explicit hyperplane sections, and to compute the whole Hilbert--Kunz function. As a result, our examples are explicit, they come in a family (Theorem~A), they exist in every positive characteristic and over finite fields such as $\mathbb F_2$, and the resulting values are algebraic numbers in $\mathbb Q(\sqrt\delta)$.

Finally, compared with Truong's work \cite{tru26}, our examples have dimension three and exist in every characteristic $p>0$, and the values $\eHK$ range over the fields $\mathbb Q(\sqrt\delta)$ for several $\delta$. Moreover, the Hilbert--Kunz function is computed exactly by a short argument based on Mumford's theorem, without recursions. On the other hand, our irrational values are attained by $\m$-primary ideals in normal rings, or by the maximal ideal of a non-normal domain (Corollary~\ref{cor:local}), whereas Truong's hypersurfaces are strongly F-regular and the irrational value is that of the maximal ideal. See however Remark~\ref{rem:hyper} for a three-dimensional hypersurface.

%Section rings built from the Fermat cubic were recently used by Trung and Truong \cite{TT} in a different context. They consider Segre products of the homogeneous coordinate ring of the Fermat cubic with polynomial rings, and study Hilbert coefficients of Frobenius powers and Hilbert--Kunz multiplicities of powers of the maximal ideal. All the Hilbert--Kunz multiplicities computed there are rational, and no abelian surfaces or non-primary ideals occur.

\subsection{Structure of the paper}
The paper is organized as follows. In Section~\ref{sec:HK}, we recall the definitions and the facts from Hilbert--Kunz theory that we need. In Section~\ref{sec:abelian}, we collect the results on abelian surfaces that we use, most importantly Mumford's index theorem and its consequences for the cohomology of line bundles. In Section~\ref{sec:setup}, we introduce the geometric setup, construct the auxiliary curves and the two families of ideal sheaves $\II_n$ and $\JJ_n$, and compute the dimensions of their spaces of global sections. In Section~\ref{sec:rings}, we pass to the section ring and prove our main results, Theorem~\ref{thm:main} and its precise versions Theorems~\ref{thm:gHK} and~\ref{thm:HK}. Finally, in Section~\ref{sec:examples}, we explain how to verify the hypotheses of our results with a computer, and we present the two explicit examples of Theorem~B.

\subsection{Acknowledgments}
We thank Holger Brenner for carefully explaining to us his construction in \cite{Bre13}. The idea for this paper originated during the workshop ``Facets of Frobenius-derived invariants'' at the Bernoulli Center, EPFL, Lausanne. We thank the organizers Alapan Mukhopadhyay, Zsolt Patakfalvi and Ilya Smirnov for providing a fruitful working environment. The author is partially supported by PRIN 2022K48YYP ``Unirationality, Hilbert schemes, and singularities'', and is a member of the INdAM group GNSAGA.

\subsection{AI declaration}
During the preparation of this work the author used Claude Opus 5.5 (Anthropic) as a research assistant, to help develop and check the arguments, to search for the explicit examples and carry out the corresponding Macaulay2 computations, and to assist with writing and reorganizing the manuscript. The direction of the project was the author's, and the author has verified all arguments and computations and takes full responsibility for the content of the paper.

%======================================================================
\section{Preliminaries on Hilbert--Kunz theory}\label{sec:HK}

Throughout this section $\kk$ is a field of characteristic $p>0$, $q=p^e$ denotes a power of $p$, and $S=\bigoplus_{m\ge0}S_m$ is a standard graded $\kk$-algebra of dimension $d$, i.e.\ $S_0=\kk$ and $S$ is generated by finitely many elements of $S_1$, with homogeneous maximal ideal $\m=S_+$. For a homogeneous ideal $I\subseteq S$ we write
\[
I\frob q=(x^q:\ x\in I),\qquad I^\sat=I:\m^\infty=\bigcup_{N\ge1}(I:\m^N),
\]
for the $q$-th Frobenius power and the saturation of $I$. If $I=(g_1,\dots,g_t)$, then $I\frob q=(g_1^q,\dots,g_t^q)$, since the Frobenius is additive. We say that a graded module $M$ \emph{lives in degrees} $\mathcal D\subseteq\mathbb Z$ if $M_m=0$ for $m\notin\mathcal D$.

\begin{definition}\label{def:HK}
Let $I\subseteq S$ be a homogeneous ideal.
\begin{enumerate}[label=(\roman*)]
\item If $I$ is $\m$-primary, the \emph{Hilbert--Kunz function} and the \emph{Hilbert--Kunz multiplicity} of $I$ are \cite{Kun69,Mon83}
\[
\HK(I,q)=\lg\bigl(S/I\frob q\bigr),\qquad \eHK(I)=\lim_{e\to\infty}\frac{\HK(I,q)}{q^d}.
\]
\item The \emph{generalized Hilbert--Kunz function} and the \emph{generalized Hilbert--Kunz multiplicity} of $I$ are \cite{EY17,DS20}
\[
\gHK(I,q)=\lg\bigl(\Hm0(S/I\frob q)\bigr),\qquad \egHK(I)=\limsup_{e\to\infty}\frac{\gHK(I,q)}{q^d}.
\]
\end{enumerate}
\end{definition}

The limit defining $\eHK(I)$ exists by \cite{Mon83}, while for non-primary ideals it is not known in general whether the limit defining $\egHK(I)$ exists \cite{DS20}. We refer to \cite{Hun13} for a survey of Hilbert--Kunz theory; here we only collect the facts needed for our purposes.

\begin{fact}\label{fact:HK}
Let $I\subseteq S$ be a homogeneous ideal.
\begin{enumerate}[label=(\alph*)]
\item $\Hm0(S/I)=I^\sat/I$, and this is a graded module of finite length.
\item If $I$ is $\m$-primary, then $\Hm0(S/I\frob q)=S/I\frob q$, so $\gHK(I,q)=\HK(I,q)$ and $\egHK(I)=\eHK(I)$.
\end{enumerate}
\end{fact}

\begin{remark}\label{rem:local}
The same definitions make sense for an ideal $I$ of a Noetherian local ring $(R,\m)$ of characteristic $p$ and dimension $d$, with $\Hm0$ the local cohomology with support in $\m$; one puts $\eHK(R)=\eHK(\m)$. For a finitely generated graded $S$-module $M$, the length of $\Hm0(M)$ equals the length of $H^0_{\m S_\m}(M_\m)$ over $S_\m$. Hence, for a homogeneous ideal $I\subseteq S$, the functions $\HK$ and $\gHK$, and the multiplicities $\eHK$ and $\egHK$, are the same whether computed in $S$ or in the local ring $S_\m$.
\end{remark}

We shall use the following special case of the formula of Watanabe and Yoshida, which compares Hilbert--Kunz multiplicities along finite extensions.

\begin{fact}[{Watanabe--Yoshida \cite[Thm.~2.7]{WY}}]\label{thm:WY}
Let $(R,\m_R)\subseteq(T,\m_T)$ be a module-finite extension of Noetherian local domains of characteristic $p$, with the same field of fractions and the same residue field, and let $I$ be an $\m_R$-primary ideal of $R$. Then $\eHK(I)=\eHK(IT)$.
\end{fact}

%======================================================================
\section{Geometry of abelian surfaces}\label{sec:abelian}

Throughout this section $\kk$ is an algebraically closed field of characteristic $p\ge0$ and $X$ is an abelian surface over $\kk$, that is, a $2$-dimensional projective algebraic group. Since $X$ is smooth, Weil and Cartier divisors agree. We write $N$ both for a divisor and for the line bundle $\OO_X(N)$, and we use additive notation (e.g.\ $mL-nD$). We denote by $N\cdot M$ the intersection number, by $\equiv$ numerical equivalence, by $\sim$ linear equivalence, and by $\NS(X)$ the N\'eron--Severi group, of rank $\rho$. We write
\[
h^i(N)=\dim_\kk H^i(X,\OO_X(N)),\qquad \chi(N)=h^0(N)-h^1(N)+h^2(N).
\]
The aim of this section is to recall that on an abelian surface the cohomology of a line bundle $N$ with $N^2\neq0$ is completely determined by the two numbers $N^2$ and $N\cdot L$, for any ample $L$ (Corollary~\ref{cor:mumford}). This, together with the absence of curves of negative self-intersection (Lemma~\ref{lem:pos}), is what makes all computations of this paper possible. These facts are well known; we include proofs of Lemma~\ref{lem:pos} and Corollary~\ref{cor:mumford} since we shall use them in a very specific form.

We first collect the standard facts that will be used; references are to Mumford's book \cite{Mum} and to Hartshorne's book \cite{Har}.

\begin{fact}\label{fact:basic}
\begin{enumerate}[label=(\alph*)]
\item \emph{Canonical bundle and $\OO_X$.} The tangent bundle of $X$ is trivial, so $\omega_X\cong\OO_X$, i.e.\ $K_X=0$. Moreover $h^0(\OO_X)=1$, $h^1(\OO_X)=2$, $h^2(\OO_X)=1$ (in general $h^i(\OO_A)=\binom gi$ for an abelian variety $A$ of dimension $g$, see \cite{Mum}); in particular $\chi(\OO_X)=0$.
\item \emph{Riemann--Roch.} For every divisor $N$, the Riemann--Roch theorem for surfaces \cite[V.1.6]{Har} and (a) give
\[
\chi(N)=\chi(\OO_X)+\tfrac12\bigl(N^2-N\cdot K_X\bigr)=\tfrac12N^2 .
\]
In particular $N^2$ is even for every divisor $N$.
\item \emph{Serre duality.} Since $\omega_X\cong\OO_X$, we have $h^i(N)=h^{2-i}(-N)$ for $i=0,1,2$.
\item \emph{Hodge index theorem} \cite[V.1.9]{Har}. The intersection form on $\NS(X)_\mathbb R=\NS(X)\otimes\mathbb R$ has signature $(1,\rho-1)$. Consequently, if $x\in\NS(X)_\mathbb R$ satisfies $x^2>0$, then the form is negative definite on $x^\perp$, and
\begin{equation}\label{eq:revCS}
(x\cdot y)^2\ge x^2\,y^2\qquad\text{for all }y\in\NS(X)_\mathbb R .
\end{equation}
(Write $y=tx+w$ with $t=(x\cdot y)/x^2$ and $w\perp x$; then $y^2=t^2x^2+w^2\le t^2x^2=(x\cdot y)^2/x^2$.)
\item \emph{No rational curves.} Every rational map from a rational variety to an abelian variety is constant \cite{Mum}, \cite[\S3]{Mil}; in particular every morphism $\mathbb P^1\to X$ is constant. Hence an integral curve $C\subset X$ has arithmetic genus $p_a(C)\ge1$, and if $p_a(C)=1$ then $C$ is smooth (otherwise its normalization would be $\mathbb P^1$).
\item \emph{Translations.} For $x\in X$ let $t_x\colon X\to X$ be the translation by $x$. For every divisor $N$, the class $t_x^*N-N$ lies in $\Pic^0(X)$, and
\[
\varphi_N\colon X\to\Pic^0(X),\qquad x\mapsto t_x^*N-N,
\]
is a homomorphism (theorem of the square, \cite[\S6, Cor.~4]{Mum}). Its kernel $K(N)=\{x\in X:\ t_x^*N\cong N\}$ is a closed subgroup of $X$. If $N$ is ample, then $K(N)$ is finite \cite[\S6, Application~1]{Mum} and $\varphi_N$ is surjective \cite[\S8, Thm.~1]{Mum}. Line bundles in $\Pic^0(X)$ are numerically trivial, so $t_x^*N\equiv N$.
\end{enumerate}
\end{fact}

The first consequence is that an abelian surface has no curves of negative self-intersection. The following lemma collects the positivity statements that we need.

\begin{lemma}[positivity]\label{lem:pos}
Let $L$ be an ample divisor on $X$.
\begin{enumerate}[label=(\roman*)]
\item Every integral curve $C\subset X$ satisfies $C^2\ge0$, with equality if and only if $C$ is a smooth curve of genus $1$. Hence every effective divisor $D$ is nef, i.e.\ $D\cdot C\ge0$ for every curve $C$; in particular $D^2\ge0$.
\item \emph{(Light cone lemma.)} Let $x,y\in\NS(X)_\mathbb R$ with $x^2>0$, $x\cdot L>0$, $y\not\equiv0$, $y^2\ge0$ and $y\cdot L\ge0$. Then $x\cdot y>0$.
\item If $N$ is a divisor with $N^2>0$ and $N\cdot L>0$, then $N$ is ample.
\item If $D\neq0$ is effective with $D^2>0$, then $D$ is ample. If $D$ is effective, then $L+D$ is ample.
\end{enumerate}
\end{lemma}

\begin{proof}
(i) By adjunction and $K_X=0$, $2p_a(C)-2=C^2+C\cdot K_X=C^2$. By Fact~\ref{fact:basic}(e), $p_a(C)\ge1$, so $C^2\ge0$, and $C^2=0$ if and only if $p_a(C)=1$, i.e.\ $C$ is smooth of genus $1$. If $D=\sum a_iC_i$ with $a_i\ge0$ and $C$ is an integral curve, then $C_i\cdot C\ge0$ for $C_i\neq C$ (distinct curves meet in finitely many points) and $C^2\ge0$; hence $D\cdot C\ge0$.

(ii) We work in $\NS(X)_\mathbb R$ modulo numerical equivalence, where the intersection form is nondegenerate, so $y\neq0$ there. We proceed in three steps.

\emph{Step 1: $x'\cdot y\neq0$ for every $x'$ with $x'^2>0$.} Since $x'^2\neq0$, we have $\NS(X)_\mathbb R=\mathbb Rx'\oplus x'^\perp$. As the form has signature $(1,\rho-1)$ and $x'$ spans a positive line, its restriction to $x'^\perp$ is negative definite (Fact~\ref{fact:basic}(d)). If $x'\cdot y=0$, then $y\in x'^\perp$ and $y\neq0$, hence $y^2<0$, contradicting $y^2\ge0$.

\emph{Step 2: $y\cdot L>0$.} Apply Step~1 with $x'=L$ (note $L^2>0$): then $y\cdot L\neq0$, and $y\cdot L\ge0$ by assumption.

\emph{Step 3: from $L$ to $x$.} For $s\in[0,1]$ put $x_s=(1-s)L+sx$. Then
\[
x_s^2=(1-s)^2L^2+2s(1-s)\,x\cdot L+s^2x^2>0 ,
\]
since all three terms are $\ge0$ (here we use $x\cdot L>0$) and the first, resp.\ the last, is $>0$ for $s<1$, resp.\ $s=1$. By Step~1 the affine function $h(s)=x_s\cdot y=(1-s)\,L\cdot y+s\,x\cdot y$ has no zero on $[0,1]$. Since $h(0)=L\cdot y>0$ by Step~2, the intermediate value theorem gives $h(1)=x\cdot y>0$. %(The hypothesis $x\cdot L>0$ is essential: it keeps the segment inside the component of $\{x'^2>0\}$ containing $L$; for instance $-x$ satisfies $(-x)^2>0$ but $(-x)\cdot y<0$.)

(iii) Let $C$ be an integral curve. Then $C^2\ge0$ by (i), $C\cdot L>0$ since $L$ is ample, and $C\not\equiv0$. By (ii) with $x=N$, $y=C$, we obtain $N\cdot C>0$. Together with $N^2>0$, the Nakai--Moishezon criterion \cite[V.1.10]{Har} shows that $N$ is ample.

(iv) If $D\neq0$ is effective, then $D\cdot L>0$ since $L$ is ample; if moreover $D^2>0$, then (iii) applies to $N=D$. For the second claim, $(L+D)^2=L^2+2\,L\cdot D+D^2>0$ because $L\cdot D\ge0$ and $D^2\ge0$ by (i), and $(L+D)\cdot L=L^2+L\cdot D>0$; apply (iii).
\end{proof}

The second, and main, ingredient is Mumford's theory of nondegenerate line bundles. A divisor $N$ is called \emph{nondegenerate} if $K(N)$ is finite. We recall that ample line bundles are nondegenerate.

\begin{theorem}[Mumford {\cite[\S16]{Mum}}]\label{thm:mumford}
Let $N$ be a divisor on the abelian surface $X$.
\begin{enumerate}[label=(\alph*)]
\item \emph{(Riemann--Roch.)} $\chi(N)^2=\deg\varphi_N$, where $\deg\varphi_N=0$ if $K(N)$ is infinite. Hence $N$ is nondegenerate if and only if $\chi(N)\neq0$.
\item \emph{(Vanishing theorem.)} If $N$ is nondegenerate, then there is exactly one index $i=i(N)\in\{0,1,2\}$ with $H^i(X,N)\neq0$.
\end{enumerate}
Both statements hold in every characteristic.
\end{theorem}

Combined with Riemann--Roch, Theorem~\ref{thm:mumford} shows that the cohomology of a line bundle with $N^2\neq0$ is concentrated in one degree and has dimension $|N^2|/2$. The degree is determined by the sign of $N^2$ and of $N\cdot L$, as follows.

\begin{corollary}\label{cor:mumford}
Let $L$ be an ample divisor and $N$ a divisor on $X$.
\begin{enumerate}[label=(\roman*)]
\item If $N\sim0$, then $h^0(N)=h^2(N)=1$ and $h^1(N)=2$.
\item If $N^2<0$, then $h^1(N)=-\frac12N^2$ and $h^0(N)=h^2(N)=0$.
\item If $N^2>0$ and $N\cdot L>0$, then $h^0(N)=\frac12N^2$ and $h^1(N)=h^2(N)=0$.
\item If $N^2>0$ and $N\cdot L<0$, then $h^2(N)=\frac12N^2$ and $h^0(N)=h^1(N)=0$.
\end{enumerate}
Moreover, if $N^2>0$ then $N\cdot L\neq0$; hence (ii)--(iv) cover all divisors with $N^2\neq0$.
\end{corollary}

\begin{proof}
(i) is Fact~\ref{fact:basic}(a). Assume $N^2\neq0$. Then $\chi(N)=\frac12N^2\neq0$ by Fact~\ref{fact:basic}(b), so $N$ is nondegenerate by Theorem~\ref{thm:mumford}(a), and by Theorem~\ref{thm:mumford}(b) all its cohomology is concentrated in the single degree $i(N)$; thus $h^{i(N)}(N)=(-1)^{i(N)}\chi(N)$.

(ii) If $i(N)$ were $0$ or $2$, then $\chi(N)=h^{i(N)}(N)\ge0$, contradicting $\chi(N)=\frac12N^2<0$. So $i(N)=1$ and $h^1(N)=-\chi(N)=-\frac12N^2$.

(iii) Here $\chi(N)>0$, so $i(N)\in\{0,2\}$. Suppose $i(N)=2$. Then $h^0(-N)=h^2(N)>0$ by Serre duality, so $-N$ is linearly equivalent to an effective divisor, which is nonzero because $N^2\neq0$. Since $L$ is ample, $(-N)\cdot L>0$, contradicting $N\cdot L>0$. Hence $i(N)=0$ and $h^0(N)=\chi(N)=\frac12N^2$.

(iv) The divisor $-N$ satisfies the hypotheses of (iii), so by Serre duality $h^i(N)=h^{2-i}(-N)$ is nonzero only for $i=2$, where it equals $\frac12N^2$.

Finally, if $N^2>0$ and $N\cdot L=0$, then $N$ lies in $L^\perp$, on which the intersection form is negative definite by Fact~\ref{fact:basic}(d) (as $L^2>0$); this contradicts $N^2>0$.
\end{proof}

\begin{remark}\label{rem:cones}
In the language of cones, Lemma~\ref{lem:pos} says that on an abelian surface the nef cone, the closure of the ample cone, and the closure of the positive cone $\{x\in\NS(X)_\mathbb R:\ x^2>0,\ x\cdot L>0\}$ all coincide. Corollary~\ref{cor:mumford} then says: a line bundle $N$ with $N^2\neq0$ has only $H^0$ if $N$ lies in the positive cone, only $H^2$ if $-N$ does, and only $H^1$ otherwise. In particular, on a plane $\langle L,D\rangle\subseteq\NS(X)_\mathbb R$ the set where $H^1\neq0$ is bounded by the two rays where the quadratic form $N\mapsto N^2$ vanishes; when the discriminant of this binary quadratic form is not a square, these rays are irrational. This is the source of irrationality in this paper.
\end{remark}

%======================================================================
\section{A geometric construction}\label{sec:setup}

In this section we fix the geometric data from which the ideals of this paper will be constructed, and introduce the numerical invariants that govern all the computations. As in Section~\ref{sec:abelian}, $\kk$ is an algebraically closed field of characteristic $p\ge0$.

\subsection{The setup}\label{ss:setup}

\begin{setup}\label{setup:geo}
Let $X$ be an abelian surface over $\kk$, let $L$ be a very ample divisor on $X$, and let $D\neq0$ be an effective divisor on $X$. Put
\[
\lambda=L^2,\qquad \mu=L\cdot D,\qquad \nu=D^2,\qquad \delta=\mu^2-\lambda\nu .
\]
We assume:
\begin{enumerate}[label=\textup{($\bigstar$)}]
\item\label{star} $L-D$ is ample, and $\delta$ is not a perfect square.
\end{enumerate}
\end{setup}

By Riemann--Roch (Fact~\ref{fact:basic}(b)), for integers $x,y$
\[
\chi(xL+yD)=\tfrac12(xL+yD)^2=\tfrac12\bigl(\lambda x^2+2\mu xy+\nu y^2\bigr),
\]
a binary quadratic form whose discriminant is $4\delta$. Applying the Hodge index inequality \eqref{eq:revCS} with $x=L$ (note $L^2=\lambda>0$) and $y=D$ we get
\[
\mu^2=(L\cdot D)^2\ \ge\ L^2\cdot D^2=\lambda\nu ,\qquad\text{so}\qquad \delta=\mu^2-\lambda\nu\ge0 ,
\]
with equality if and only if $D$ is numerically proportional to $L$. Since $0$ is a perfect square, hypothesis~\ref{star} forces $\delta\neq0$; hence $\delta>0$. We put
\[
\chi_\pm(t)=\tfrac12\bigl(\lambda t^2\pm2\mu t+\nu\bigr),\qquad\text{so that}\qquad \chi(xL\pm yD)=y^2\chi_\pm(x/y)\quad(y\neq0),
\]
and we let $\alpha<\beta$ be the roots of $\chi_-$, i.e.\ the values of $t$ for which $(tL-D)^2=0$:
\[
\alpha=\frac{\mu-\sqrt\delta}{\lambda},\qquad \beta=\frac{\mu+\sqrt\delta}{\lambda}.
\]
The roots of $\chi_+$ are $-\beta<-\alpha$. Since $\delta$ is not a square, $\alpha$ and $\beta$ are irrational.

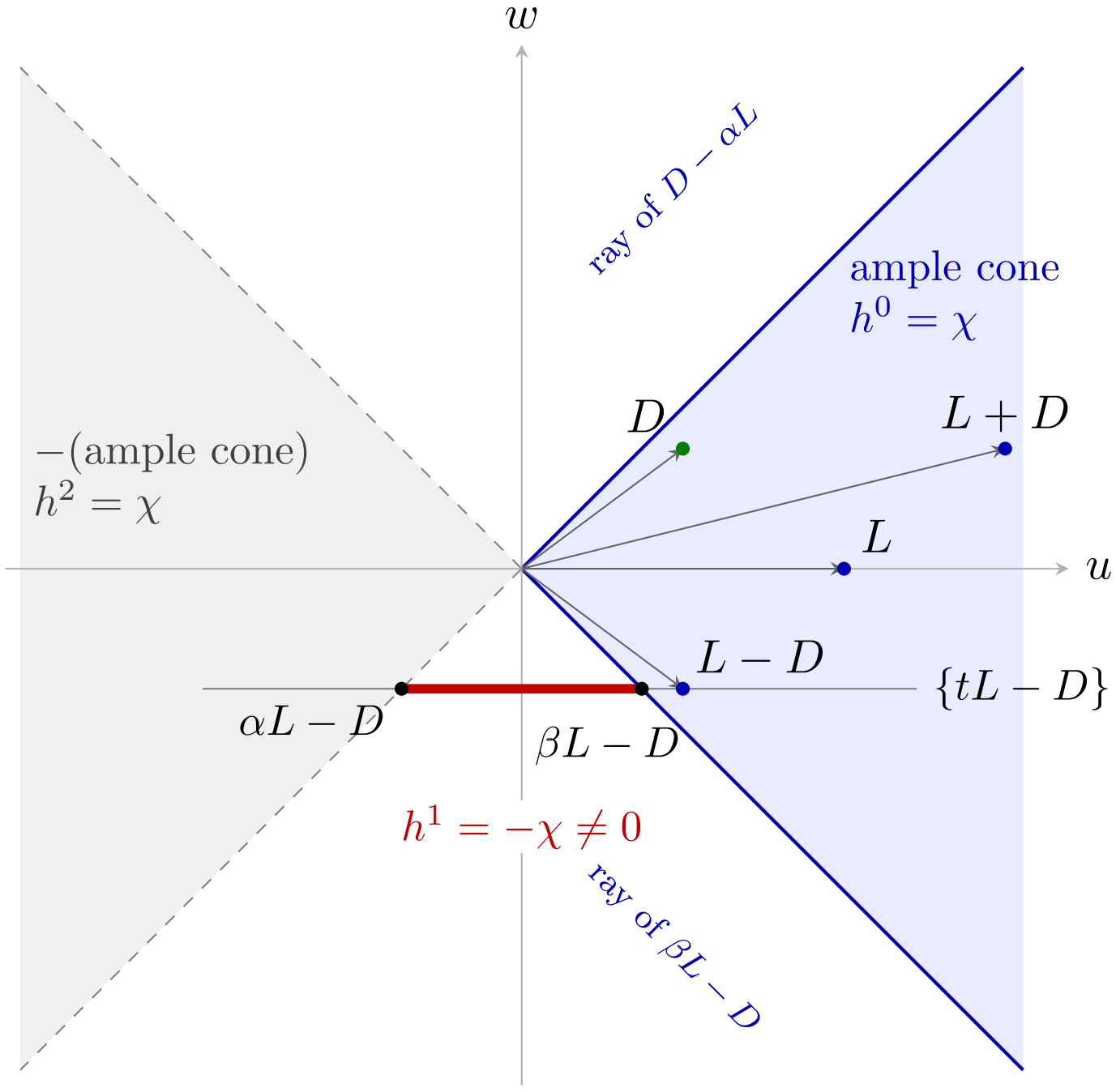
\begin{figure}[ht]
\centering
\begin{tikzpicture}[scale=0.62,>=stealth]
  % positive (= ample) cone and its negative
  \fill[blue!8] (0,0) -- (6.6,6.6) -- (6.6,-6.6) -- cycle;
  \fill[gray!12] (0,0) -- (-6.6,6.6) -- (-6.6,-6.6) -- cycle;
  \draw[thick,blue!70!black] (0,0) -- (6.6,6.6);
  \draw[thick,blue!70!black] (0,0) -- (6.6,-6.6);
  \draw[dashed,gray] (0,0) -- (-6.6,6.6);
  \draw[dashed,gray] (0,0) -- (-6.6,-6.6);
  \draw[gray!60,->] (-6.8,0) -- (7.2,0) node[right,black] {$u$};
  \draw[gray!60,->] (0,-6.8) -- (0,6.9) node[above,black] {$w$};
  % the line tL-D
  \draw[gray] (-4.2,-1.581) -- (5.2,-1.581) node[right,black,font=\small] {$\{tL-D\}$};
  \draw[line width=2.2pt,red!75!black] (-1.581,-1.581) -- (1.581,-1.581);
  \fill (-1.581,-1.581) circle (2.6pt) node[below left,font=\small] {$\alpha L-D$};
  \fill (1.581,-1.581) circle (2.6pt) node[below=5pt,xshift=-8pt,font=\small] {$\beta L-D$};
  % classes
  \foreach \x/\y in {4.243/0, 2.121/1.581, 2.121/-1.581, 6.364/1.581}
     \draw[->,gray!80!black] (0,0) -- (\x,\y);
  \fill[blue!70!black] (4.243,0) circle (2.6pt) node[above right,black] {$L$};
  \fill[green!50!black] (2.121,1.581) circle (2.6pt) node[above left,black] {$D$};
  \fill[blue!70!black] (2.121,-1.581) circle (2.6pt) node[above right=-1pt,black] {$L-D$};
  \fill[blue!70!black] (6.364,1.581) circle (2.6pt) node[above,black] {$L+D$};
  % labels
  \node[blue!70!black,align=left,font=\small] at (5.7,3.6) {ample cone\\ $h^0=\chi$};
  \node[gray!50!black,align=left,font=\small] at (-4.6,1.2) {$-$(ample cone)\\ $h^2=\chi$};
  \node[red!75!black,font=\small,fill=white,inner sep=1pt] at (0,-3.4) {$h^1=-\chi\neq0$};
  \node[blue!70!black,font=\scriptsize,rotate=45] at (2.0,5.0) {ray of $D-\alpha L$};
  \node[blue!70!black,font=\scriptsize,rotate=-45] at (2.0,-5.0) {ray of $\beta L-D$};
\end{tikzpicture}
\caption{The plane $\langle L,D\rangle\subseteq\NS(X)_\mathbb R$ in the coordinates $(u,w)$, in which $(xL+yD)^2=u^2-w^2$; drawn to scale for $(\lambda,\mu,\nu)=(18,9,2)$, the example of Section~\ref{ss:fermat}. The boundary rays of the ample cone are spanned by the irrational classes $D-\alpha L$ and $\beta L-D$. On the line of classes $tL-D$, the line bundles have nonzero $H^1$ exactly on the open segment $\alpha<t<\beta$.}
\label{fig:cone}
\end{figure}

Figure~\ref{fig:cone} illustrates the situation in the plane $\langle L,D\rangle\subseteq\NS(X)_\mathbb R$. In the coordinates
\[
u=\frac{\lambda x+\mu y}{\sqrt\lambda}=\frac{(xL+yD)\cdot L}{\sqrt\lambda},\qquad w=\sqrt{\frac\delta\lambda}\;y ,
\]
one has $(xL+yD)^2=u^2-w^2$, so the positive cone becomes the cone $|w|<u$; by Remark~\ref{rem:cones} it is the ample cone. The classes $tL-D$, $t\in\mathbb R$, form the horizontal line $w=-\sqrt{\delta/\lambda}$, which meets the boundary of the negative cone at $t=\alpha$ and the boundary of the positive cone at $t=\beta$. By Corollary~\ref{cor:mumford}, for $n\ge1$ and $j\in\mathbb Z$ the line bundle $jL-nD$ has only $H^2$ if $j/n<\alpha$, only $H^1$ if $\alpha<j/n<\beta$, and only $H^0$ if $j/n>\beta$. Hypothesis~\ref{star} says that $L-D$ lies in the ample cone; on the line $\{tL-D\}$ this is equivalent to $\beta<1$ (Lemma~\ref{lem:numbers}(ii)), i.e.\ the point $L-D$ (where $t=1$) lies to the right of $\beta L-D$.

\begin{notation}
For a subset $A\subseteq\mathbb R$ we write $\one_A$ for its indicator function: $\one_A(t)=1$ if $t\in A$ and $\one_A(t)=0$ otherwise. When $A=\{a\}$ is a single point we simply write $\one_a$; for instance, for integers $m,n$ we have $\one_m(n)=1$ if $n=m$ and $\one_m(n)=0$ otherwise.
\end{notation}

\begin{lemma}\label{lem:numbers}
In Setup~\ref{setup:geo}:
\begin{enumerate}[label=(\roman*)]
\item $\lambda>\mu>0$ and $\nu>0$; in particular $D$ is ample.
\item $0<\alpha<\beta<1$, and $\alpha+\beta=2\mu/\lambda$.
\item For $n\ge1$ and $j\in\mathbb Z$ we have $(jL\pm nD)^2\neq0$, and, with $t=j/n$,
\begin{align}
h^1(jL-nD)&=-n^2\chi_-(t)\,\one_{(\alpha,\beta)}(t), & h^0(jL-nD)&=n^2\chi_-(t)\,\one_{(\beta,\infty)}(t),\label{eq:h1minus}\\
h^1(jL+nD)&=-n^2\chi_+(t)\,\one_{(-\beta,-\alpha)}(t), & h^0(jL+nD)&=n^2\chi_+(t)\,\one_{(-\alpha,\infty)}(t).\label{eq:h1plus}
\end{align}
Moreover $h^0(jL)=\frac\lambda2 j^2$ for $j>0$, $h^0(jL)=0$ for $j<0$, and $h^1(jL)=0$ for $j\ne0$.
\end{enumerate}
\end{lemma}

\begin{proof}
(i) Since $D\ne0$ is effective and $L$ is ample, $\mu=L\cdot D>0$. Since $L-D$ is ample, $\lambda-\mu=L\cdot(L-D)>0$. By Lemma~\ref{lem:pos}(i), $\nu=D^2\ge0$. If $\nu$ were $0$, then $\delta=\mu^2$ would be a square; so $\nu>0$, and $D$ is ample by Lemma~\ref{lem:pos}(iv).

(ii) We have seen that $\delta>0$, so $\alpha<\beta$ are real and $\alpha+\beta=2\mu/\lambda$. Next, $\alpha>0$ means $\mu>\sqrt\delta$, i.e.\ $\mu^2>\mu^2-\lambda\nu$, i.e.\ $\lambda\nu>0$, which holds by (i). Finally, $\beta<1$ means $\sqrt\delta<\lambda-\mu$. As $\lambda-\mu>0$, this is equivalent to $\delta<(\lambda-\mu)^2$, i.e.\ to
\[
(\lambda-\mu)^2-\delta=\lambda^2-2\lambda\mu+\lambda\nu=\lambda\,(L-D)^2>0,
\]
which holds because $L-D$ is ample.

(iii) We have $(jL\pm nD)^2=2\chi(jL\pm nD)=2n^2\chi_\pm(t)$. If this were $0$, then $\pm t$ would be a root of $\lambda s^2-2\mu s+\nu$; but these roots are irrational because $\delta$ is not a square, while $t\in\mathbb Q$. So Corollary~\ref{cor:mumford}(ii)--(iv) applies, and it remains to determine the signs. For $jL-nD$: $\chi_-(t)<0$ exactly for $\alpha<t<\beta$, which gives $h^1$. Otherwise $\chi_-(t)>0$ and the degree is $(jL-nD)\cdot L=n(\lambda t-\mu)$, which is positive if and only if $t>\mu/\lambda$. Since $\mu/\lambda=(\alpha+\beta)/2$, the conditions $\chi_-(t)>0$ and $t>\mu/\lambda$ together mean $t>\beta$; this gives $h^0$ (and for $t<\alpha$ the cohomology sits in degree $2$). For $jL+nD$ the argument is the same with $\chi_+$, whose roots are $-\beta<-\alpha$ with midpoint $-\mu/\lambda$, and with degree $n(\lambda t+\mu)$. The statements about $jL$ follow from Corollary~\ref{cor:mumford}(iii),(iv), since $(jL)^2=\lambda j^2$.
\end{proof}

%----------------------------------------------------------------------
\subsection{Auxiliary curves and ideal sheaves}\label{ss:sheaves}

The ideals of Section~\ref{sec:rings} are generated by powers of two sections $a\in H^0(X,L)$ and $b\in H^0(X,2L)$, and, for the second ideal, also by a power of a third section $z_1\in H^0(X,L)$. To construct $a$ and $b$ we need, besides $D$, two auxiliary curves: a curve $D'\in|L-D|$ and a curve $G\in|L+D|$. In this subsection we show that these curves exist with the required general position properties, define $a$ and $b$, and then study the two families of ideal sheaves $\II_n$ (generated by $a^n,b^n$) and $\JJ_n$ (generated by $a^n,b^n,z_1^n$) on $X$. Their cohomology is computed in Section~\ref{ss:counts}.

\begin{lemma}\label{lem:data}
In Setup~\ref{setup:geo}:
\begin{enumerate}[label=(\roman*)]
\item $h^0(L-D)=\frac12(L-D)^2>0$. So there is an effective $D'\in|L-D|$, and $L\cdot D'=\lambda-\mu$.
\item There is an effective $G\in|L+D|$ with no component in common with $D$; and then a general member of $|L+D|$ has the same property.
\item For such $G$, the scheme-theoretic intersection $Z=D\cap G$ is finite of length $D\cdot G=\mu+\nu$.
\item Given $D'$ and $G$, a general $s\in H^0(X,L)$ does not vanish identically on any component of $D'$, nor at any point of $Z$; and, given such an $s$, a general $s'\in H^0(X,L)$ does not vanish at any point of the finite set $D'\cap\operatorname{div}(s)$.
\end{enumerate}
\end{lemma}

\begin{proof}
(i) $L-D$ is ample, so Corollary~\ref{cor:mumford}(iii) gives $h^0(L-D)=\frac12(L-D)^2>0$. If $D'\in|L-D|$, then $D'\equiv L-D$, so $L\cdot D'=\lambda-\mu$.

(ii) Fix $x\in X$. By Fact~\ref{fact:basic}(f), $P_x=t_x^*D-D\in\Pic^0(X)$, and since $L$ is ample there is $y\in X$ with $\varphi_L(y)=t_y^*L-L=-P_x$. Then
\[
L+D-t_x^*D=L-P_x\sim t_y^*L ,
\]
so $|L+D-t_x^*D|=|t_y^*L|=t_y^*|L|$ is base point free (as $|L|$ is). Hence it contains a member $H$ that contains no component of $D$ (for each component, the members containing it form a proper linear subspace). Put $G=t_x^*D+H\in|L+D|$. It remains to choose $x$ so that $t_x^*D$ has no component in common with $D$. For components $C,C'$ of $D$, the set $\{x: t_x^*C'=C\}$ is empty or a coset of the stabilizer $\{x:t_x^*C'=C'\}$, which is a closed subgroup of $X$ (it equals $\bigcap_{c\in C'}(C'-c)$), and is proper because $C'\neq X$. So the bad $x$ form a finite union of closed subsets of dimension at most $1$, hence a proper closed subset of $X$, and a general $x$ works. Finally, the condition ``no common component with $D$'' is open in the (irreducible) projective space $|L+D|$, so it holds for a general member.

(iii) Since $D$ and $G$ have no common component, their intersection is a finite scheme, of length $D\cdot G=D\cdot(L+D)=\mu+\nu$.

(iv) $L$ is very ample, hence base point free: for a given curve or point, the sections of $L$ vanishing on it form a proper linear subspace of $H^0(X,L)$. Finitely many such conditions are imposed (the components of $D'$, the points of $Z$, then the points of $D'\cap\operatorname{div}(s)$).
\end{proof}

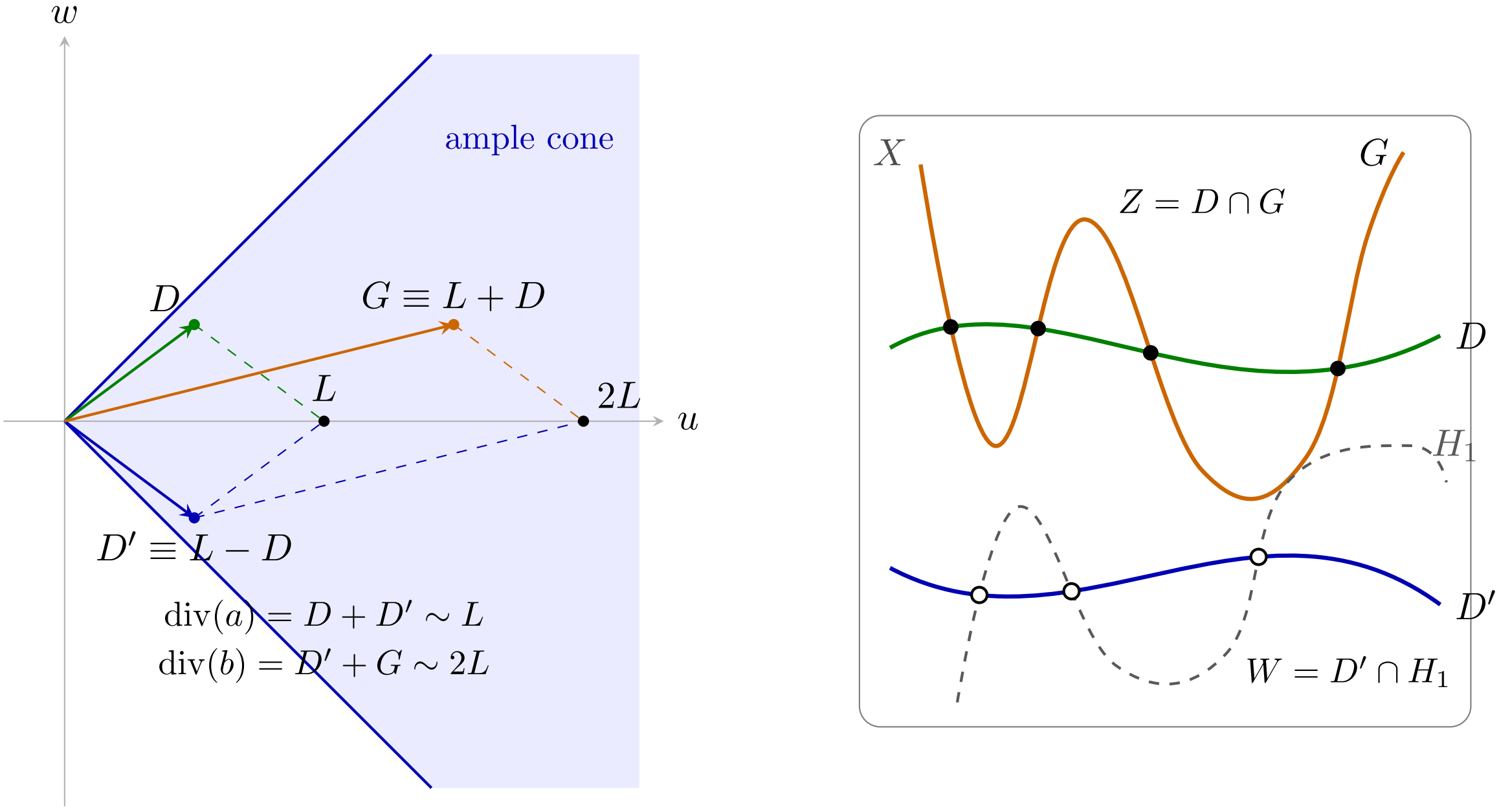
\begin{figure}[ht]
\centering
\resizebox{\textwidth}{!}{%
\begin{tikzpicture}[scale=0.62,>=stealth]
\begin{scope}
  \fill[blue!8] (0,0) -- (6.0,6.0) -- (9.4,6.0) -- (9.4,-6.0) -- (6.0,-6.0) -- cycle;
  \draw[thick,blue!70!black] (0,0) -- (6.0,6.0);
  \draw[thick,blue!70!black] (0,0) -- (6.0,-6.0);
  \draw[gray!60,->] (-1,0) -- (9.8,0) node[right,black] {$u$};
  \draw[gray!60,->] (0,-6.3) -- (0,6.3) node[above,black] {$w$};
  % parallelograms
  \draw[dashed,green!50!black] (2.121,1.581) -- (4.243,0);
  \draw[dashed,blue!70!black] (2.121,-1.581) -- (4.243,0);
  \draw[dashed,orange!80!black] (6.364,1.581) -- (8.486,0);
  \draw[dashed,blue!70!black] (2.121,-1.581) -- (8.486,0);
  \draw[->,thick,green!50!black] (0,0) -- (2.121,1.581);
  \draw[->,thick,blue!70!black] (0,0) -- (2.121,-1.581);
  \draw[->,thick,orange!80!black] (0,0) -- (6.364,1.581);
  \fill[green!50!black] (2.121,1.581) circle (2.6pt) node[above left,black] {$D$};
  \fill[blue!70!black] (2.121,-1.581) circle (2.6pt) node[below,black] {$D'\equiv L-D$};
  \fill[orange!80!black] (6.364,1.581) circle (2.6pt) node[above,black] {$G\equiv L+D$};
  \fill (4.243,0) circle (2.6pt) node[above=2pt,black] {$L$};
  \fill (8.486,0) circle (2.6pt) node[above right,black] {$2L$};
  \node[font=\small,align=center] at (4.243,-3.6) {$\operatorname{div}(a)=D+D'\sim L$\\[2pt] $\operatorname{div}(b)=D'+G\sim 2L$};
  \node[blue!70!black,font=\small] at (7.6,4.6) {ample cone};
  \node[font=\small] at (4.5,-6.9) {(a) classes in $\langle L,D\rangle\subseteq\NS(X)_{\mathbb R}$};
\end{scope}
\begin{scope}[xshift=13cm,yshift=-5cm]
  \draw[rounded corners=6pt,gray] (0,0) rectangle (10,10);
  \node[gray!60!black] at (0.5,9.4) {$X$};
  % D
  \draw[very thick,green!50!black,name path=D] (0.5,6.2) .. controls (3,7.6) and (6,4.6) .. (9.5,6.4) node[right,black] {$D$};
  % G
  \draw[very thick,orange!80!black,name path=G] plot[smooth,tension=0.7] coordinates {(1.0,9.2)(2.2,4.6)(3.7,8.3)(5.6,4.2)(7.3,4.4)(8.3,8.0)(8.9,9.4)} node[left,black] {$G$};
  % D'
  \draw[very thick,blue!70!black,name path=Dp] (0.5,2.6) .. controls (3.5,1.0) and (6.5,4.2) .. (9.5,2.0) node[right,black] {$D'$};
  % H1
  \draw[thick,dashed,gray!70!black,name path=H] plot[smooth,tension=0.7] coordinates {(1.6,0.4)(2.6,3.6)(4.2,1.0)(6.0,1.2)(7.0,4.0)(9.0,4.6)(9.6,4.0)};
  \node[gray!70!black] at (9.75,4.6) {$H_1$};
  % Z points: approximate intersections of D and G
  \fill[name intersections={of=D and G,name=z,total=\t}] \foreach \i in {1,...,\t} {(z-\i) circle (3.6pt)};
  \node[font=\small,fill=white,inner sep=1pt] at (5.6,8.6) {$Z=D\cap G$};
  % W points
  \draw[thick,fill=white,name intersections={of=Dp and H,name=w,total=\t}] \foreach \i in {1,...,\t} {(w-\i) circle (3.6pt)};
  \node[font=\small,fill=white,inner sep=1pt] at (8.0,0.9) {$W=D'\cap H_1$};
  \node[font=\small] at (5,-1.9) {(b) the curves on $X$ (schematic)};
\end{scope}
\end{tikzpicture}}
\caption{The auxiliary curves, drawn for $(\lambda,\mu,\nu)=(18,9,2)$ as in Figure~\ref{fig:cone}. (a) The classes of $D'$ and $G$ in the plane $\langle L,D\rangle$; the two parallelograms show $D+D'\sim L$ and $D'+G\sim2L$, i.e.\ the divisors of $a$ and $b$. (b) A schematic picture of the curves on $X$: $D$ and $G$ meet in the finite scheme $Z$ (black dots), and $D'$ meets $H_1=\operatorname{div}(z_1)$ in $W$ (white dots); $H_1$ does not meet $Z$. The numbers of points are only illustrative.}
\label{fig:aux}
\end{figure}

\begin{setup}\label{setup:aux}
In Setup~\ref{setup:geo}, we fix the following data.
\begin{enumerate}[label=(\alph*)]
\item Curves $D'\in|L-D|$ and $G\in|L+D|$ as in Lemma~\ref{lem:data}; so $D$ and $G$ have no common component, and $Z=D\cap G$ is a finite scheme of length $\mu+\nu$. For $n\ge1$ let $Z_n=nD\cap nG$, the finite scheme defined locally by $s_D^n,s_G^n$; it is supported on $Z$ and has length $(nD)\cdot(nG)=(\mu+\nu)n^2$.
\item Sections $s_D,s_{D'},s_G$ with divisors $D,D',G$, and
\[
a=s_Ds_{D'}\in H^0(X,L),\qquad b=s_{D'}s_G\in H^0(X,2L);
\]
indeed $D+D'\sim L$ and $D'+G\sim 2L$, so $\operatorname{div}(a)=D+D'$ and $\operatorname{div}(b)=D'+G$. (The curve $D'$ may share components with $D$ or with $G$.)
\item A section $z_1\in H^0(X,L)$ whose divisor $H_1=\operatorname{div}(z_1)$ has no component in common with $D'$ and does not meet $Z$; it exists by Lemma~\ref{lem:data}(iv). Put $W=D'\cap H_1$, a finite set, and $W_n=nD'\cap nH_1$.
\item For $n\ge1$, the ideal sheaves
\[
\II_n=\operatorname{im}\Bigl(\OO_X(-nL)\oplus\OO_X(-2nL)\xrightarrow{(a^n,\,b^n)}\OO_X\Bigr),\qquad
\JJ_n=\II_n+z_1^n\,\OO_X(-nL)\subseteq\OO_X ,
\]
i.e.\ $\II_n$ is generated by $a^n,b^n$ and $\JJ_n$ by $a^n,b^n,z_1^n$.
\end{enumerate}
See Figure~\ref{fig:aux}.
\end{setup}

Recall that a point $x$ of $X$ is an \emph{associated point} of a coherent sheaf $\mathcal F$ if the maximal ideal $\m_x$ of $\OO_{X,x}$ is an associated prime of the stalk $\mathcal F_x$. On an affine open $\operatorname{Spec}A$ where $\mathcal F=\widetilde M$, these are the primes in $\Ass_A(M)$. A coherent sheaf has finitely many associated points, among them the generic points of the irreducible components of its support. A section of a line bundle is a nonzerodivisor on $\mathcal F$ if and only if it does not vanish at any associated point of $\mathcal F$ \cite[Section~31.2 and Lemma~31.16.1]{STA}: injectivity can be checked on stalks, the zerodivisors on $\mathcal F_x$ are the elements of the primes in $\Ass(\mathcal F_x)$, and these primes correspond to the associated points of $\mathcal F$ specializing to $x$ \cite[Theorems~6.1 and~6.2]{Mat}.

\begin{lemma}\label{lem:resol}
In Setup~\ref{setup:aux}, $\II_n=\OO_X(-nD')\cdot\II_{Z_n}$, and there is an exact sequence
\[
0\to\OO_X(-2nL-nD)\xrightarrow{\binom{s_G^n}{-s_D^n}}\OO_X(-nL)\oplus\OO_X(-2nL)\xrightarrow{(a^n,\,b^n)}\II_n\to0 .
\]
The associated points of $\OO_X/\II_n$ are the generic points of the components of $D'$ and the points of $Z$; in particular they do not depend on $n$.
\end{lemma}

\begin{proof}
Work locally at a point $x\in X$, and write $d,d',g$ for local equations of $D,D',G$ in the regular local ring $\OO_{X,x}$ of dimension $2$. Then $a^n=d'^nd^n$ and $b^n=d'^ng^n$, so $\II_{n,x}=d'^n(d^n,g^n)=d'^n\,\II_{Z_n,x}$. The Koszul complex on $d^n,g^n$ is exact. Indeed, if $x\notin Z$, one of $d,g$ is a unit and $(d^n,g^n)=\OO_{X,x}$. If $x\in Z$, then $(d^n,g^n)$ is $\m_x$-primary, because $D\cap G$ is finite; so $d^n,g^n$ is a system of parameters of the $2$-dimensional regular, hence Cohen--Macaulay, local ring $\OO_{X,x}$, and therefore a regular sequence \cite[Theorems~17.4 and~17.8]{Mat}. Hence the kernel of $(u,v)\mapsto d'^n(d^nu+g^nv)$ is $\{(g^nw,-d^nw)\}\cong\OO_{X,x}$ (as $d'^n$ is a nonzerodivisor). Globally, the kernel is the line bundle $\OO_X(-nL-nG)=\OO_X(-2nL-nD)$, embedded by $(s_G^n,-s_D^n)$, which gives the sequence. For the associated points, use the exact sequence
\[
0\to\OO_X(-nD')\otimes\OO_{Z_n}\longrightarrow\OO_X/\II_n\longrightarrow\OO_X/\OO_X(-nD')=\OO_{nD'}\to0 ,
\]
coming from $\II_n\subseteq\OO_X(-nD')$ with quotient $\OO_X(-nD')/\OO_X(-nD')\II_{Z_n}$. The associated points of $\OO_{nD'}$ are the generic points of the components of $D'$, and those of $\OO_{Z_n}$ are the points of $Z$; this gives $\subseteq$. Conversely, the points of $Z$ are associated because $\OO_{Z_n}(-nD')$ is a submodule, and the generic points of the components of $D'$ are minimal points of the support.
\end{proof}

\begin{lemma}\label{lem:J}
In Setup~\ref{setup:aux}:
\begin{enumerate}[label=(\roman*)]
\item $\JJ_n$ is the ideal sheaf of the complete intersection $W_n=nD'\cap nH_1$, a finite scheme of length $(\lambda-\mu)n^2$ supported on $W$. There is an exact sequence
\[
0\to\OO_X(-nD'-nL)\to\OO_X(-nD')\oplus\OO_X(-nL)\to\JJ_n\to0 .
\]
\item $z_1$ is a nonzerodivisor on $\OO_X/\II_n$, and there is an exact sequence
\[
0\to\II_n(-nL)\xrightarrow{\binom{z_1^n}{-\iota}}\II_n\oplus\OO_X(-nL)\xrightarrow{(\iota,\ z_1^n)}\JJ_n\to0,
\]
where $\iota$ denotes inclusions.
\end{enumerate}
\end{lemma}

\begin{proof}
(i) Near a point of $Z$, the local equation of $H_1$ is a unit (as $H_1\cap Z=\emptyset$), so $\JJ_n=\OO_X$ there, and $W_n$ does not meet $Z$. Away from $Z$, $\II_{Z_n}=\OO_X$, so $\II_n=\OO_X(-nD')$ and $\JJ_n=(d'^n,h^n)$ locally, where $h$ is a local equation of $H_1$. Since $D'$ and $H_1$ have no common component, the Koszul complex on $d'^n,h^n$ is exact, as in the proof of Lemma~\ref{lem:resol}; so $\JJ_n$ is the ideal of the complete intersection $W_n$, of length $(nD')\cdot(nH_1)=n^2\,D'\cdot L=(\lambda-\mu)n^2$, and the Koszul complex gives the sequence. Here we use that $\JJ_n=\OO_X(-nD')+z_1^n\OO_X(-nL)$: away from $Z$ this holds because $\II_n=\OO_X(-nD')$, and near $Z$ both sides equal $\OO_X$.

(ii) By Lemma~\ref{lem:resol}, the associated points of $\OO_X/\II_n$ are the generic points of the components of $D'$ and the points of $Z$. By assumption, $z_1$ does not vanish at any of them, thus it is a nonzerodivisor on $\OO_X/\II_n$. The map $(\iota,z_1^n)$ is onto $\JJ_n$ by definition. Its kernel consists of the pairs $(u,v)$ with $u=-z_1^nv$, $u\in\II_n$; then $z_1^nv\in\II_n$, hence $v\in\II_n(-nL)$ by the nonzerodivisor property, and the pair is the image of $v$.
\end{proof}

\begin{remark}[geometric picture]\label{rem:picture}
The two families of sheaves are obtained by successive cuts. The generators $a^n,b^n$ have the common factor $s_{D'}^n$, so $\OO_X/\II_n$ is supported on the curve $D'$ together with the finite set $Z$: by Lemma~\ref{lem:resol}, a local function lies in $\II_n$ if and only if it is of the form $s_{D'}^n g$ with $g$ in the ideal of the fat points $Z_n$. Cutting further with $z_1^n$ removes $Z$, since $z_1$ is a unit near $Z$, and cuts the curve $D'$ down to the finite set $W=D'\cap H_1$; thus $\OO_X/\JJ_n$ is supported on $W$. We shall see that the two parts of $\OO_X/\II_n$ play different roles: the curve $nD'$ carries the irrational contribution (through the groups $H^1((m-2n)L-nD)$ of Theorem~\ref{thm:first}), the points $Z$ give the rational contribution $\mu+\nu$ (Theorem~\ref{thm:second} and Lemma~\ref{lem:intc}), and the length of $W_n$ produces the term $k(\lambda-\mu)$ in the formula for $\eHK$ of Section~\ref{sec:rings}.
\end{remark}

%----------------------------------------------------------------------
\subsection{Cohomological counts}\label{ss:counts}

We now compute, for every $n\ge1$ and every degree $m$, the global sections of the twisted sheaves $\II_n(mL)$ and $\JJ_n(mL)$, and compare them with the sections coming from the generators. The defects are expressed through two piecewise polynomial functions $\varphi$ and $c$, and will give the generalized Hilbert--Kunz function in Section~\ref{sec:rings}.

We write $\II_n(mL)=\II_n\otimes\OO_X(mL)$, and similarly for $\JJ_n$. We shall repeatedly use the following elementary consequence of the long exact cohomology sequence: for an exact sequence of sheaves $0\to C\to A\oplus B\to\mathcal F\to0$,
\begin{equation}\label{eq:count}
h^0(\mathcal F)=h^0(A)+h^0(B)-h^0(C)+\dim\ker\bigl(H^1(C)\to H^1(A)\oplus H^1(B)\bigr).
\end{equation}

\subsubsection*{Sections of $\II_n$}
Define the compactly supported continuous function
\[
\varphi(t)=\begin{cases}-\chi_-(t)=-\tfrac12(\lambda t^2-2\mu t+\nu),&\alpha\le t\le\beta,\\0&\text{otherwise,}\end{cases}
\]
and, for $n\ge1$,
\[
f(n)=\sum_{j\in\mathbb Z}n^2\varphi(j/n)=\sum_{\alpha n<j<\beta n}\Bigl(-\frac\lambda2j^2+\mu jn-\frac\nu2n^2\Bigr).
\]
By Lemma~\ref{lem:numbers}, we have $h^1(jL-nD)=n^2\varphi(j/n)$ for all $n\ge1$ and $j\in\mathbb Z$.

\begin{theorem}[sections of $\II_n$]\label{thm:first}
In Setup~\ref{setup:aux}, let $n\ge1$ and $m\in\mathbb Z$, and consider the map
\[
\rho_m\colon H^0\bigl((m-n)L\bigr)\oplus H^0\bigl((m-2n)L\bigr)\xrightarrow{(a^n,\,b^n)}H^0\bigl(\II_n(mL)\bigr).
\]
Then the following facts hold.
\begin{enumerate}[label=(\roman*)]
\item $\dim\operatorname{coker}\rho_m=h^1\bigl((m-2n)L-nD\bigr)=n^2\varphi\bigl((m-2n)/n\bigr)$. In particular $\operatorname{coker}\rho_m=0$ unless $(2+\alpha)n<m<(2+\beta)n$, and
\[
\sum_{m\in\mathbb Z}\dim\operatorname{coker}\rho_m=f(n).
\]
\item $h^0(\II_n(mL))=h^0((m-n)L)+h^0((m-2n)L)-h^0((m-2n)L-nD)+h^1((m-2n)L-nD)$.
\end{enumerate}
\end{theorem}

\begin{proof}
Twist the sequence of Lemma~\ref{lem:resol} by $mL$ and take cohomology:
\[
H^0(A)\oplus H^0(B)\xrightarrow{\rho_m}H^0(\II_n(mL))\to H^1(C)\to H^1(A)\oplus H^1(B),
\]
with $A=(m-n)L$, $B=(m-2n)L$, $C=(m-2n)L-nD$. So $\operatorname{coker}\rho_m=\ker(H^1(C)\to H^1(A)\oplus H^1(B))$. By Lemma~\ref{lem:numbers}(iii), $H^1(A)\oplus H^1(B)=0$ unless $m\in\{n,2n\}$. For $m=n$, $C=-n(L+D)$, and $L+D$ is ample (Lemma~\ref{lem:pos}(iv)), so $h^1(C)=h^1(n(L+D))=0$ by Serre duality and Corollary~\ref{cor:mumford}(iii). For $m=2n$, $C=-nD$, and $D$ is ample (Lemma~\ref{lem:numbers}(i)), so again $h^1(C)=0$. Hence in all cases the kernel is all of $H^1(C)$, whose dimension is $n^2\varphi((m-2n)/n)$ by \eqref{eq:h1minus}. This vanishes unless $\alpha<(m-2n)/n<\beta$, and summing over $m$, i.e.\ over $j=m-2n$, gives $f(n)$. Part (ii) is \eqref{eq:count} applied to the same sequence.
\end{proof}

\subsubsection*{Sections of $\JJ_n$}
Define the compactly supported function
\[
c(t)=\begin{cases}
\chi_+(t),& -\alpha\le t\le 0,\\
\mu t+\frac\nu2,& 0\le t\le 1-\beta,\\
\mu-\frac\lambda2(t-1)^2,& 1-\beta\le t\le 1+\alpha,\\
2\mu+\frac\nu2-\mu t,& 1+\alpha\le t\le 2,\\
\chi_-(t-2),& 2\le t\le 2+\alpha,\\
0&\text{otherwise,}
\end{cases}
\qquad
\gamma(n)=\sum_{j\in\mathbb Z}n^2c(j/n)\quad(n\ge1).
\]
By Lemma~\ref{lem:numbers}(ii) the intervals are in increasing order, and $c$ is continuous: at $1-\beta$ and $1+\alpha$ this amounts to $\chi_-(\beta)=\chi_-(\alpha)=0$.

\begin{theorem}[sections of $\JJ_n$]\label{thm:second}
In Setup~\ref{setup:aux}, for $n\ge1$ and $m\in\mathbb Z$ put
\[
c_m(n)=h^0(\JJ_n(mL))-h^0(\II_n(mL))-h^0((m-n)L)+h^0(\II_n((m-n)L)).
\]
Then $c_m(n)$ is the dimension of the cokernel of the map
\[
H^0(\II_n(mL))\oplus H^0((m-n)L)\xrightarrow{(\iota,\ z_1^n)}H^0(\JJ_n(mL)),
\]
and
\[
c_m(n)=n^2c\Bigl(\frac{m-n}{n}\Bigr)-\one_m(n)+\one_m(3n).
\]
In particular $c_m(n)=0$ unless $(1-\alpha)n<m<(3+\alpha)n$, and $\sum_{m\in\mathbb Z}c_m(n)=\gamma(n)$.
\end{theorem}

\begin{proof}
The first statement follows from the long exact sequence of Lemma~\ref{lem:J}(ii) twisted by $mL$, since $H^0$ is left exact. For the formula we compute the three $h^0$'s of ideal sheaves with \eqref{eq:count}. The values $h^0(\II_n(mL))$ and $h^0(\II_n((m-n)L))$ are given by Theorem~\ref{thm:first}(ii). For $\JJ_n(mL)$ use Lemma~\ref{lem:J}(i): here $A=mL-nD'\sim(m-n)L+nD$ (as $D'\sim L-D$), $B=(m-n)L$ and $C=mL-nD'-nL\sim(m-2n)L+nD$. If $H^1(C)\ne0$, then $(m-2n)/n\in(-\beta,-\alpha)$ by Lemma~\ref{lem:numbers}, so $s=(m-n)/n\in(1-\beta,1-\alpha)$, which lies in $(0,1)$ by Lemma~\ref{lem:numbers}(ii). Then $H^1(A)=0$ by Lemma~\ref{lem:numbers} (as $s>-\alpha$) and $H^1(B)=0$ (as $s\neq0$). Thus the kernel in \eqref{eq:count} is $H^1(C)$, and
\[
h^0(\JJ_n(mL))=h^0((m-n)L+nD)+h^0((m-n)L)-h^0((m-2n)L+nD)+h^1((m-2n)L+nD).
\]
Substituting and putting $j=m-n$ (the terms $h^0((m-2n)L)$ cancel, and $h^0(jL)$ survives with coefficient $-1$), we get
\begin{multline*}
c_m(n)=h^0(jL+nD)-h^0((j-n)L+nD)+h^1((j-n)L+nD)\\
+h^0((j-n)L-nD)-h^1((j-n)L-nD)-h^0(jL)\\
+h^0((j-2n)L)-h^0((j-2n)L-nD)+h^1((j-2n)L-nD).
\end{multline*}
By Lemma~\ref{lem:numbers}(iii), with $t=j/n$, the nine terms are
{\small
\begin{align*}
h^0(jL+nD)&=n^2\chi_+(t)\,\one_{(-\alpha,\infty)}(t), & h^0((j-n)L+nD)&=n^2\chi_+(t-1)\,\one_{(1-\alpha,\infty)}(t),\\
h^0(jL)&=\tfrac\lambda2n^2t^2\,\one_{(0,\infty)}(t), & h^0((j-2n)L)&=\tfrac\lambda2n^2(t-2)^2\,\one_{(2,\infty)}(t),\\
h^0((j-n)L-nD)&=n^2\chi_-(t-1)\,\one_{(1+\beta,\infty)}(t), & h^0((j-2n)L-nD)&=n^2\chi_-(t-2)\,\one_{(2+\beta,\infty)}(t),
\end{align*}
\begin{align*}
h^1((j-n)L+nD)&=-n^2\chi_+(t-1)\,\one_{(1-\beta,1-\alpha)}(t),\\
h^1((j-n)L-nD)&=-n^2\chi_-(t-1)\,\one_{(1+\alpha,1+\beta)}(t),\\
h^1((j-2n)L-nD)&=-n^2\chi_-(t-2)\,\one_{(2+\alpha,2+\beta)}(t),
\end{align*}
}
except for the trivial bundle, the only degenerate bundle that occurs. Indeed, Lemma~\ref{lem:numbers}(iii) covers $jL\pm nD$ for all $j$, and $jL$ for $j\neq0$. For $j=0$, we have $h^0(jL)=1$  and for $j=2n$, we have $h^0((j-2n)L)=1$. On the other hand, plugging in $j=0$ or $j=2n$ in the formulas above would give $0$. Thus, in order to write the formulas in a compact way, we introduce the corrections $-\one_m(n)$ and $+\one_m(3n)$. 
Finally, since $\alpha,\beta$ are irrational, $t$ never equals one of the irrational breakpoints. By Lemma~\ref{lem:numbers}(ii) the breakpoints are ordered as
\[
-\alpha<0<1-\beta<1-\alpha<1+\alpha<1+\beta<2<2+\alpha<2+\beta .
\]
We add the terms interval by interval, using $\chi_+(t)-\frac\lambda2t^2=\mu t+\frac\nu2$ and $\chi_\pm(t-1)=\frac\lambda2(t-1)^2\pm\mu(t-1)+\frac\nu2$:
\begin{itemize}
\item on $(-\infty,-\alpha)$ all terms vanish;
\item on $(-\alpha,0)$ only the first term survives: $\chi_+(t)$;
\item on $(0,1-\beta)$: $\chi_+(t)-\frac\lambda2t^2=\mu t+\frac\nu2$;
\item on $(1-\beta,1+\alpha)$ the term $-\chi_+(t-1)$ is added (as $h^1((j-n)L+nD)$ on $(1-\beta,1-\alpha)$, and as $-h^0((j-n)L+nD)$ on $(1-\alpha,1+\alpha)$): $\mu t+\frac\nu2-\chi_+(t-1)=\mu-\frac\lambda2(t-1)^2$;
\item on $(1+\alpha,2)$ the term $+\chi_-(t-1)$ is added (in the same two ways): $\mu-\frac\lambda2(t-1)^2+\chi_-(t-1)=2\mu+\frac\nu2-\mu t$;
\item on $(2,2+\alpha)$ the term $\frac\lambda2(t-2)^2$ is added: $2\mu+\frac\nu2-\mu t+\frac\lambda2(t-2)^2=\chi_-(t-2)$;
\item on $(2+\alpha,\infty)$ the term $-\chi_-(t-2)$ is added: $0$.
\end{itemize}
This is $n^2c(t)$. Summing over $m$ gives $\gamma(n)$, as the two corrections cancel.
\end{proof}

%\begin{remark}[heuristic]
%We shall see in Section~\ref{sec:rings} that $\int c=\mu+\nu+\int\varphi$. The rational part $\mu+\nu=D\cdot G$ is the length of $Z$: near the points of $Z$ the section $z_1$ is a unit, and the contribution of $\OO_{Z_n}$, of length $(\mu+\nu)n^2$, is recorded over a range of $n$ degrees, giving $(\mu+\nu)n^3$. The irrational part comes from the curve $nD'$ and equals $\int\varphi$ once more.
%\end{remark}

%======================================================================
\section{Section rings and irrational Hilbert--Kunz multiplicities}\label{sec:rings}

From now on the base field has positive characteristic. In this section we pass from the geometry of Section~\ref{sec:setup} to the homogeneous coordinate ring of the abelian surface in a suitable projective embedding, and compute the relevant (generalized) Hilbert--Kunz functions exactly.

%----------------------------------------------------------------------
\subsection{The section ring}\label{ss:ring}

\begin{setup}\label{setup:ring}
Let $\kk$ be an algebraically closed field of characteristic $p>0$, and assume Setups~\ref{setup:geo} and~\ref{setup:aux}. Assume moreover that $L$ is \emph{projectively normal}, i.e.\ the embedding $X\subseteq\mathbb P(H^0(X,L)^\vee)$ given by $L$ has a normal homogeneous coordinate ring. Since $X$ is normal, this is equivalent to the surjectivity of $H^0(\mathbb P,\OO(m))\to H^0(X,mL)$ for all $m\ge0$ \cite[Ex.~II.5.14]{Har}, i.e.\ to the section ring
\[
S=R(X,L)=\bigoplus_{m\ge0}H^0(X,mL)
\]
being generated by $S_1=H^0(X,L)$. In this case $S$ is the homogeneous coordinate ring of $X$. Thus $S$ is a normal standard graded $\kk$-algebra, and we put $\m=S_+$. Choose $z_2\in S_1$ which does not vanish at any point of the finite set $W=D'\cap H_1$; this is possible by Lemma~\ref{lem:data}(iv). The sections $a\in S_1$, $b\in S_2$, $z_1\in S_1$ of Setup~\ref{setup:aux} are elements of $S$, and we consider the ideals
\[
\fa=(a,b),\qquad \fb=(a,b,z_1),\qquad I_k=(a,b,z_1,z_2^k)\quad(k\ge1).
\]
For $q=p^e$ we have $\fa\frob q=(a^q,b^q)$, $\fb\frob q=(a^q,b^q,z_1^q)$ and $I_k\frob q=(a^q,b^q,z_1^q,z_2^{kq})$.
\end{setup}

We collect some algebraic properties of the section ring $S$ in the following proposition. Recall that $X$ is \emph{ordinary} if the Frobenius $F^*\colon H^1(X,\OO_X)\to H^1(X,\OO_X)$ is bijective.

\begin{proposition}\label{lem:S}\label{prop:F}
In Setup~\ref{setup:ring}:
\begin{enumerate}[label=(\roman*)]
\item $S$ is a normal standard graded domain of dimension $3$ and multiplicity $\lambda=L^2$, with $\operatorname{Proj}S=X$.
\item $\Hm0(S)=\Hm1(S)=0$, $\Hm2(S)=\Hm2(S)_0\cong H^1(X,\OO_X)\cong\kk^2$, and $\Hm3(S)_m\cong H^2(X,mL)$ for all $m$. In particular $S$ is generalized Cohen--Macaulay but not Cohen--Macaulay.
\item $S$ is not F-rational.
\item The following are equivalent: (a) $X$ is ordinary; (b) $S$ is F-split; (c) $S$ is F-pure; (d) $S$ is F-injective.
\end{enumerate}
\end{proposition}

\begin{proof}
(i) $S$ is a domain because $X$ is integral, and $S_1=H^0(X,L)$ embeds $X$ since $L$ is very ample; so $\operatorname{Proj}S=X$, $\dim S=\dim X+1=3$, and the multiplicity of $S$ is the degree $L^2$ of $X$ in this embedding. Normality is part of projective normality (Setup~\ref{setup:ring}).

(ii) By the Serre--Grothendieck correspondence \cite[Ch.~20]{BS} there is an exact sequence $0\to\Hm0(S)\to S\to\bigoplus_{m\in\mathbb Z}H^0(X,mL)\to\Hm1(S)\to0$ and there are isomorphisms $\Hm{i+1}(S)\cong\bigoplus_{m\in\mathbb Z}H^i(X,mL)$ for $i\ge1$. Since $S$ is the full section ring and $H^0(X,mL)=0$ for $m<0$, the middle map is an isomorphism, so $\Hm0(S)=\Hm1(S)=0$. By Lemma~\ref{lem:numbers}(iii), $H^1(X,mL)=0$ for $m\ne0$, while $h^1(\OO_X)=2$. A Cohen--Macaulay ring of dimension $3$ has $\Hm2=0$.

(iii) An F-rational ring which is a homomorphic image of a Cohen--Macaulay ring is Cohen--Macaulay \cite{HH94}, and $S$ is a quotient of a polynomial ring; so the conclusion follows from (ii). 

(iv) (b)$\Rightarrow$(c) is clear, and (c)$\Rightarrow$(d) is \cite[Lemma~3.3]{Fed}. (d)$\Rightarrow$(a): under the isomorphism $\Hm2(S)_0\cong H^1(X,\OO_X)$ of Proposition~\ref{lem:S}(ii), the Frobenius of $S$ acts as $F^*$. If $S$ is F-injective, this $p$-linear map of a finite-dimensional vector space over the perfect field $\kk$ is injective, hence bijective, and $X$ is ordinary. (a)$\Rightarrow$(b): an ordinary abelian variety is Frobenius split \cite{MS}, i.e.\ there is an $\OO_X$-linear map $\sigma\colon F_*\OO_X\to\OO_X$ with $\sigma(1)=1$. By the projection formula $F_*\OO_X(pmL)=F_*(F^*\OO_X(mL))\cong F_*\OO_X\otimes\OO_X(mL)$, so $\sigma$ induces maps $\sigma_m\colon S_{pm}=H^0(X,pmL)\to H^0(X,mL)=S_m$. Define $\Phi\colon S\to S$ by $\Phi(s)=\sigma_m(s)$ for $s\in S_{pm}$, and $\Phi(s)=0$ for $s$ homogeneous of degree not divisible by $p$. Then $\Phi(r^ps)=r\,\Phi(s)$ and $\Phi(1)=1$, so $\Phi$ is a Frobenius splitting of $S$.
\end{proof}

The next lemma translates saturations into sections of ideal sheaves. For a homogeneous ideal $I\subseteq S$ we denote by $\widetilde I\subseteq\OO_X$ its ideal sheaf; if $I$ is generated by homogeneous elements $g_i$ of degrees $d_i$, then $\widetilde I$ is the image of $\bigoplus_i\OO_X(-d_iL)\to\OO_X$ given by the $g_i$. 

\begin{lemma}\label{lem:sat}
Let $I\subseteq S$ be a homogeneous ideal. Then:
\begin{enumerate}[label=(\roman*)]
\item $(I^\sat)_m=H^0(X,\widetilde I(mL))$ for $m\ge0$; hence $\Hm0(S/I)_m=H^0(X,\widetilde I(mL))/I_m$ for $m\ge0$, and $\Hm0(S/I)_m=0$ for $m<0$.
\item The associated primes of $S/I$ other than $\m$ correspond to the associated points of $\OO_X/\widetilde I$, and a homogeneous element $s\in S_d$ lies in such a prime if and only if the section $s$ of $dL$ vanishes at the corresponding point.
\end{enumerate}
\end{lemma}

\begin{proof}
(i) By the Serre--Grothendieck correspondence \cite[Ch.~20]{BS}, for every finitely generated graded $S$-module $M$ there is an exact sequence, natural in $M$,
\[
0\to\Hm0(M)\to M\to\bigoplus_{m\in\mathbb Z}H^0\bigl(X,\widetilde M\otimes\OO_X(mL)\bigr)\to\Hm1(M)\to0 .
\]
For $M=S$, Proposition~\ref{lem:S}(ii) identifies $S$ with $\bigoplus_mH^0(X,mL)$. For $M=I$ we have $\Hm0(I)=0$, as $S$ is a domain, and by naturality with respect to $I\subseteq S$ the middle map is the inclusion of $I$ into the homogeneous ideal $\Gamma_*(\widetilde I)=\bigoplus_mH^0(X,\widetilde I(mL))\subseteq S$. Hence $\Gamma_*(\widetilde I)/I\cong\Hm1(I)$. From $0\to I\to S\to S/I\to0$ and $\Hm0(S)=\Hm1(S)=0$ we get $\Hm1(I)\cong\Hm0(S/I)$, which has finite length; so $\Gamma_*(\widetilde I)/I$ has finite length and $\Gamma_*(\widetilde I)\subseteq I^\sat$. Conversely, $I^\sat/I$ has finite length, so $I$ and $I^\sat$ have the same ideal sheaf, and applying the above to $I^\sat$ gives $I^\sat\subseteq\Gamma_*(\widetilde I)$. Thus $(I^\sat)_m=H^0(X,\widetilde I(mL))$, which vanishes for $m<0$, and the rest follows from $\Hm0(S/I)=I^\sat/I$.

(ii) This is the usual correspondence between homogeneous primes $P\ne\m$ of $S$ and points of $\operatorname{Proj}S$, under which $(S/I)_{(P)}$ is the stalk of $\OO_X/\widetilde I$ at the corresponding point; see \cite[II.5]{Har}.
\end{proof}

%----------------------------------------------------------------------
\subsection{Technical lemmas}\label{ss:technical}

We need two lemmas from Vraciu's paper \cite{Vra16}, in a graded form which keeps track of the degrees in which the modules live. For the convenience of the reader we include the short proofs.

\begin{lemma}[{Vraciu \cite[Lemmas~2.2 and~2.3]{Vra16}}]\label{lem:vraciu}
Let $I\subseteq S$ be a homogeneous ideal and $s\in S$ a homogeneous element with $(I:s)=(I:s^2)=I^\sat$. Then there is an exact sequence of graded $S$-modules, with degree-preserving maps,
\[
0\to\Hm0(S/I)\to\Hm0\bigl(S/(I+sS)\bigr)\to\Hm0\bigl(S/(I^\sat+sS)\bigr)\to0 .
\]
\end{lemma}

\begin{proof}
Put $I'=I^\sat=(I:s)$. First, $I'\cap(I+sS)=I$: if $x=i+sy\in I'$ with $i\in I$, then $s^2y=sx-si\in I$, so $y\in(I:s^2)=(I:s)$, hence $sy\in I$ and $x\in I$. Therefore the natural map $I'/I\to S/(I+sS)$ is injective, with cokernel $S/(I'+sS)$, and we obtain an exact sequence of graded modules with degree-preserving maps
\[
0\to I'/I\to S/(I+sS)\to S/(I'+sS)\to0 .
\]
Since $I'/I=\Hm0(S/I)$ has finite length, $\Hm0(I'/I)=I'/I$ and $\Hm1(I'/I)=0$, and the long exact sequence of local cohomology gives the claim.
\end{proof}

\begin{lemma}[{Vraciu \cite[Facts~1.5(b)]{Vra16}}]\label{lem:colon}
Let $I\subseteq S$ be a homogeneous ideal and $s\in S$ homogeneous of positive degree. If $s$ does not belong to any associated prime of $S/I$ other than $\m$, and $s\cdot\Hm0(S/I)=0$, then $(I:s)=(I:s^2)=I^\sat$.
\end{lemma}

\begin{proof}
The associated primes of $S/I^\sat$ are those of $S/I$ other than $\m$ \cite[Facts~1.5(a)]{Vra16}, so $s$ is a nonzerodivisor on $S/I^\sat$. Hence $(I:s^i)\subseteq(I^\sat:s^i)=I^\sat$ for $i=1,2$. Conversely, $s$ kills $I^\sat/I=\Hm0(S/I)$, so $s^iI^\sat\subseteq I$.
\end{proof}

Next we collect the analytic facts about the functions $\varphi$ and $c$ of Section~\ref{ss:counts}, and about the sums $f(n)=\sum_jn^2\varphi(j/n)$ and $\gamma(n)=\sum_jn^2c(j/n)$.

\begin{lemma}\label{lem:intc}
$\displaystyle\int_{\mathbb R}\varphi(t)\,dt=\frac{2\,\delta^{3/2}}{3\lambda^2}$ and $\displaystyle\int_{\mathbb R}c(t)\,dt=\mu+\nu+\int_{\mathbb R}\varphi(t)\,dt$. Moreover $f(n)/n^3\to\int\varphi$ and $\gamma(n)/n^3\to\int c$ as $n\to\infty$.
\end{lemma}

\begin{proof}
Since $\chi_-(t)=\frac\lambda2(t-\alpha)(t-\beta)$ and $\beta-\alpha=2\sqrt\delta/\lambda$,
\[
\int\varphi=-\frac\lambda2\int_\alpha^\beta(t-\alpha)(t-\beta)\,dt=\frac\lambda{12}(\beta-\alpha)^3=\frac{2\,\delta^{3/2}}{3\lambda^2}.
\]
For $\int c$, write $\ell(t)=\mu t+\frac\nu2$. Substituting $t=-s$ on $(-\alpha,0)$ and $t=s+2$ on $(2,2+\alpha)$, and using $\chi_+(-s)=\chi_-(s)$, the first and last pieces of $c$ contribute $2\int_0^\alpha\chi_-$. Substituting $t=2-s$ on $(1+\alpha,2)$, the fourth piece becomes $\int_0^{1-\alpha}\ell$. On $(1-\beta,1+\alpha)$ we have $\mu-\frac\lambda2(t-1)^2=\ell(t)-\chi_+(t-1)$, so the second and third pieces together give $\int_0^{1+\alpha}\ell-\int_{-\beta}^{\alpha}\chi_+=\int_0^{1+\alpha}\ell-\int_{-\alpha}^{\beta}\chi_-$. Now
\[
\int_0^{1+\alpha}\ell+\int_0^{1-\alpha}\ell=\mu(1+\alpha^2)+\nu,\qquad
\int_{-\alpha}^{\beta}\chi_-=\int_{-\alpha}^{0}\chi_-+\int_0^\alpha\chi_--\int\varphi ,
\]
and $\int_0^\alpha\chi_--\int_{-\alpha}^0\chi_-=\int_0^\alpha(\chi_-(s)-\chi_-(-s))\,ds=-\int_0^\alpha2\mu s\,ds=-\mu\alpha^2$. Altogether
\[
\int c=2\int_0^\alpha\chi_-+\mu(1+\alpha^2)+\nu-\int_{-\alpha}^0\chi_--\int_0^\alpha\chi_-+\int\varphi=\mu+\nu+\int\varphi .
\]
Finally, $f(n)/n^3=\frac1n\sum_j\varphi(j/n)$ and $\gamma(n)/n^3=\frac1n\sum_jc(j/n)$ are Riemann sums of continuous functions with compact support, so they converge to the integrals.
\end{proof}

%----------------------------------------------------------------------
\subsection{Main results}\label{ss:main}

We first state the main result in a self-contained form, using only the intersection numbers of $L$ and $D$ and general choices of the auxiliary sections. The precise versions, Theorems~\ref{thm:gHK} and~\ref{thm:HK} below, compute the Hilbert--Kunz functions exactly, for explicit choices satisfying the conditions of Setups~\ref{setup:aux} and~\ref{setup:ring}.

\begin{theorem}[irrational Hilbert--Kunz multiplicities]\label{thm:main}
Let $X$ be an abelian surface over an algebraically closed field $\kk$ of characteristic $p>0$, let $L$ be a very ample and projectively normal line bundle on $X$ with section ring $S$, and let $D\ne0$ be an effective divisor such that $L-D$ is ample. Put
\[
\lambda=L^2,\qquad\mu=L\cdot D,\qquad\nu=D^2,\qquad\delta=\mu^2-\lambda\nu,
\]
and assume that $\delta$ is not a perfect square. Let $a\in S_1$ with $\operatorname{div}(a)=D+D'$ for an effective divisor $D'$ (such $a$ exists). Let $b\in S_2$ be a general section vanishing on $D'$, and let $z_1,z_2\in S_1$ be general. Then
\[
\egHK(a,b)=\frac{2\,\delta^{3/2}}{3\lambda^2}
\qquad\text{and}\qquad
\eHK(a,b,z_1,z_2^k)=k(\lambda-\mu)+\mu+\nu+\frac{4\,\delta^{3/2}}{3\lambda^2}\quad\text{for every }k\ge4,
\]
and both numbers are irrational. Moreover, if $I=(a,b,z_1,z_2^k)$ and $\Lambda=\kk+I\subseteq S$, then the local domain $\Lambda_I$ satisfies $\eHK(\Lambda_I)=\eHK(I)$.
\end{theorem}

\begin{proof}
The existence of $a$ is Lemma~\ref{lem:data}(i). The sections of $2L$ vanishing on $D'$ are the products $s_{D'}s$ with $s\in H^0(X,L+D)$, and by Lemma~\ref{lem:data}(ii) the divisor $G=\operatorname{div}(s)$ of a general $s$ has no component in common with $D$. By Lemma~\ref{lem:data}(iv), general $z_1,z_2\in S_1$ then satisfy the conditions of Setups~\ref{setup:aux}(c) and~\ref{setup:ring}. So we are in Setup~\ref{setup:ring}, and since $\alpha<1$, every $k\ge4$ satisfies $k>2+2\alpha$. The statement follows from Theorems~\ref{thm:gHK} and~\ref{thm:HK} and Corollary~\ref{cor:local} below.
\end{proof}

\begin{remark}
	In geometric terms, the formula of Theorem~\ref{thm:main} can be interpreted as follows: $\eHK(a,b,z_1,z_2^k)=k\,(L\cdot D')+D\cdot G+2\,\egHK(a,b)$, where $G\in|L+D|$ is the residual divisor of $D'$ in $\operatorname{div}(b)$.
\end{remark}

We now turn to the precise statements. Recall that $0<\alpha<\beta<1$ (Lemma~\ref{lem:numbers}(ii))
and that $\fa=(a,b)$ and $\fb=(a,b,z_1)$, thus 
\begin{equation}\label{eq:sheaves}
	\widetilde{\fa\frob q}=\II_q,\qquad \widetilde{\fb\frob q}=\JJ_q .
\end{equation}

\begin{theorem}[generalized Hilbert--Kunz function of $\fa$]\label{thm:gHK}
In Setup~\ref{setup:ring}, for every $q=p^e$:
\begin{enumerate}[label=(\roman*)]
\item $\gHK(\fa,q)=f(q)=\displaystyle\sum_{\alpha q<j<\beta q}\Bigl(-\frac\lambda2j^2+\mu jq-\frac\nu2q^2\Bigr)$.
\item The limit $\egHK(\fa)=\lim_{e\to\infty}\gHK(\fa,q)/q^3$ exists, and
\[
\egHK(\fa)=\frac{2\,\delta^{3/2}}{3\lambda^2}\notin\mathbb Q .
\]
\end{enumerate}
\end{theorem}

\begin{proof}
Fix $m\ge0$.  Since	$\widetilde{\fa\frob q}=\II_q$, by Lemma~\ref{lem:sat}(i) we have $((\fa\frob q)^\sat)_m=H^0(X,\II_q(mL))$, while $(\fa\frob q)_m=a^qS_{m-q}+b^qS_{m-2q}$ is the image of the map $\rho_m$ of Theorem~\ref{thm:first}. Hence, by Theorem~\ref{thm:first}(i) and since $\Hm0(S/\fa\frob q)_m=0$ for $m<0$ by Lemma~\ref{lem:sat}(i),
\begin{equation}\label{eq:degA}
\dim_\kk\Hm0(S/\fa\frob q)_m=q^2\varphi\Bigl(\frac{m-2q}{q}\Bigr)\qquad\text{for all }m\in\mathbb Z;
\end{equation}
in particular $\Hm0(S/\fa\frob q)$ lives in degrees $(2+\alpha)q<m<(2+\beta)q$.
Summing over $m$, i.e.\ over $j=m-2q$, gives (i). By Lemma~\ref{lem:intc}, $f(q)/q^3\to\int\varphi=2\delta^{3/2}/(3\lambda^2)$. This number is irrational, because $\delta^{3/2}=\delta\sqrt\delta$ and $\delta$ is a positive integer which is not a square.
\end{proof}

\begin{proposition}[generalized Hilbert--Kunz function of $\fb$]\label{prop:gHKb}
In Setup~\ref{setup:ring}, for every $q=p^e$ put $T_q=(\fa\frob q)^\sat+z_1^qS$. Then:
\begin{enumerate}[label=(\roman*)]
\item $(\fa\frob q:z_1^q)=(\fa\frob q:z_1^{2q})=(\fa\frob q)^\sat$, and there is an exact sequence of graded modules
\[
0\to\Hm0(S/\fa\frob q)\to\Hm0(S/\fb\frob q)\to\Hm0(S/T_q)\to0 .
\]
\item $\dim_\kk\Hm0(S/T_q)_m=c_m(q)$ for all $m$, with $c_m(q)$ as in Theorem~\ref{thm:second}. In particular $\Hm0(S/T_q)$ and $\Hm0(S/\fb\frob q)$ live in degrees $(1-\alpha)q<m<(3+\alpha)q$.
\item $\gHK(\fb,q)=f(q)+\gamma(q)$, and
\[
\egHK(\fb)=\mu+\nu+\frac{4\,\delta^{3/2}}{3\lambda^2}\notin\mathbb Q .
\]
\end{enumerate}
\end{proposition}

\begin{proof}
(i) By Lemma~\ref{lem:resol}, the associated points of $\OO_X/\II_q$ are the generic points of the components of $D'$ and the points of $Z$, and $z_1$ vanishes at none of them (Setup~\ref{setup:aux}(c)). Since	$\widetilde{\fa\frob q}=\II_q$, by Lemma~\ref{lem:sat}(ii), $z_1^q$ lies in no associated prime of $S/\fa\frob q$ other than $\m$. By \eqref{eq:degA} in the proof of Theorem~\ref{thm:gHK}, $\Hm0(S/\fa\frob q)$ lives in degrees $(2+\alpha)q<m<(2+\beta)q$; multiplication by $z_1^q$ raises degrees by $q$, and $(3+\alpha)q>(2+\beta)q$ because $\beta-\alpha<1$. So $z_1^q$ kills $\Hm0(S/\fa\frob q)$, and we conclude by Lemmas~\ref{lem:colon} and~\ref{lem:vraciu}, as $\fa\frob q+z_1^qS=\fb\frob q$.

(ii) The ideal sheaf of $T_q$ is $\II_q+z_1^q\OO_X(-qL)=\JJ_q$, so by Lemma~\ref{lem:sat}(i) $(T_q^\sat)_m=H^0(X,\JJ_q(mL))$ and $((\fa\frob q)^\sat)_m=H^0(X,\II_q(mL))$ for $m\ge0$. Hence $(T_q)_m=((\fa\frob q)^\sat)_m+z_1^qS_{m-q}$ is the image of the map
\[
H^0(\II_q(mL))\oplus H^0((m-q)L)\xrightarrow{(\iota,\ z_1^q)}H^0(\JJ_q(mL)),
\]
and $\dim\Hm0(S/T_q)_m$ is the dimension of its cokernel, which is $c_m(q)$ by Theorem~\ref{thm:second}; for $m<0$ both vanish. The degree range for $\Hm0(S/T_q)$ is part of Theorem~\ref{thm:second}, and that for $\Hm0(S/\fb\frob q)$ follows from (i), since $(1-\alpha)q<(2+\alpha)q$ and $(2+\beta)q<(3+\alpha)q$.

(iii) By (i), (ii) and Theorem~\ref{thm:second}, $\gHK(\fb,q)=f(q)+\sum_mc_m(q)=f(q)+\gamma(q)$. The value of $\egHK(\fb)$ follows from Lemma~\ref{lem:intc}.
\end{proof}

\begin{theorem}[Hilbert--Kunz function of $I_k$]\label{thm:HK}
In Setup~\ref{setup:ring}, let $k$ be an integer with $k>2+2\alpha$. Then $I_k=(a,b,z_1,z_2^k)$ is $\m$-primary, and for every $q=p^e$
\[
\HK(I_k,q)=k(\lambda-\mu)\,q^3+f(q)+\gamma(q).
\]
In particular
\[
\eHK(I_k)=k(\lambda-\mu)+\mu+\nu+\frac{4\,\delta^{3/2}}{3\lambda^2}\notin\mathbb Q .
\]
\end{theorem}

\begin{proof}
By Proposition~\ref{prop:gHKb}, $\Hm0(S/\fb\frob q)$ has length $f(q)+\gamma(q)$ and lives in degrees $(1-\alpha)q<m<(3+\alpha)q$. We recall that the ideal sheaf of $\fb\frob q$ is $\JJ_q$, which by Lemma~\ref{lem:J}(i) is the ideal of the finite scheme $W_q$ supported on $W$. So, by Lemma~\ref{lem:sat}(ii), the associated primes of $S/\fb\frob q$ other than $\m$ correspond to the points of $W$, and $z_2$ lies in none of them. Multiplication by $z_2^{kq}$ raises degrees by $kq$, and $(1-\alpha)q+kq>(3+\alpha)q$ since $k>2+2\alpha$; so $z_2^{kq}$ kills $\Hm0(S/\fb\frob q)$. By Lemmas~\ref{lem:colon} and~\ref{lem:vraciu}, applied to $I=\fb\frob q$ and $s=z_2^{kq}$,
\[
\lg\left(\Hm0\bigl(S/I_k\frob q\bigr)\right)=\lg\left(\Hm0(S/\fb\frob q)\right)+\lg\left(\Hm0\bigl(M/z_2^{kq}M\bigr)\right),\qquad \text{ with }M=S/(\fb\frob q)^\sat .
\]
We compute this length through the Hilbert function of $M$, which is the Hilbert function of the finite scheme $W_q$ in the embedding given by $L$. By Lemma~\ref{lem:sat}(i), $M_m=H^0(X,mL)/H^0(X,\JJ_q(mL))$ for $m\ge0$, and $M_m=0$ for $m<0$. Twisting $0\to\JJ_q\to\OO_X\to\OO_{W_q}\to0$ by $mL$ shows that $M_m$ is the image of the restriction map $H^0(X,mL)\to H^0(\OO_{W_q}(mL))\cong H^0(\OO_{W_q})$, where the last isomorphism holds because a line bundle on a finite scheme is trivial. Thus, as for the Hilbert function of a set of points in projective space, $h(m)=\dim_\kk M_m$ is the number of conditions imposed by $W_q$ on sections of $mL$. We have $h(m)\le N$ for all $m$, where $N=\lg(\OO_{W_q})=(\lambda-\mu)q^2$ by Lemma~\ref{lem:J}(i), and $h(m)=N$ for $m\gg0$, since then $H^1(\JJ_q(mL))=0$ by Serre vanishing. Under the inclusion $M_m\subseteq H^0(\OO_{W_q})$, multiplication by $z_2\colon M_{m-1}\to M_m$ becomes multiplication by the restriction of $z_2$ to $W_q$, which is a unit because $z_2$ does not vanish on $W$; hence it is injective. Therefore, with $K=kq$, we obtain
\[
\dim_\kk(M/z_2^KM)_m=h(m)-h(m-K)\qquad\text{for all }m\in\mathbb Z .
\]
This vanishes for $m\gg0$, so $M/z_2^KM$ has finite length and equals its $\Hm0$. Summing over $m\le T$ for $T\gg0$, the sum telescopes:
\[
\lg\bigl(M/z_2^{kq}M\bigr)=\sum_{m=T-K+1}^{T}h(m)=K\cdot N=k(\lambda-\mu)\,q^3 .
\]
The ideal sheaf of $I_k\frob q$ is $\JJ_q+z_2^{kq}\OO_X(-kqL)=\OO_X$, because $z_2$ does not vanish on $W$; so $S/I_k\frob q$ has finite length and equals its $\Hm0$. In particular, this shows that $I_k$ is $\m$-primary, and in general
\[
\HK(I_k,q)=k(\lambda-\mu)q^3+f(q)+\gamma(q).
\]
The value of $\eHK(I_k)$ follows from Lemma~\ref{lem:intc}, and it is irrational because $\int\varphi$ is irrational (Theorem~\ref{thm:gHK}) while the other terms are rational. Finally, notice that $\alpha<1$, so $k\ge4$ always satisfies $k>2+2\alpha$, while $k\ge3$ does if $\alpha<\frac12$.
\end{proof}

From an $\m$-primary ideal with irrational Hilbert--Kunz multiplicity we obtain a local domain with the same property. The following argument is a variant of \cite[Thm.~8.2]{Bre13}, where the subring generated by the generators of the ideal is used, together with completions, and the multiplicity is obtained up to a rational factor. Using the whole ideal avoids completions and gives an equality.

\begin{corollary}\label{cor:local}
In Setup~\ref{setup:ring}, let $k>2+2\alpha$ and $\Lambda=\kk+I_k\subseteq S$. Then $\Lambda$ is a Noetherian graded domain of dimension $3$ with homogeneous maximal ideal $I_k$, and the local domain $\Lambda_{I_k}$ satisfies
\[
\eHK(\Lambda_{I_k})=\eHK(I_k)=k(\lambda-\mu)+\mu+\nu+\frac{4\,\delta^{3/2}}{3\lambda^2}\notin\mathbb Q .
\]
\end{corollary}

\begin{proof}
Let $r_1=1,r_2,\dots,r_N\in S$ be homogeneous elements whose classes form a $\kk$-basis of the finite-dimensional vector space $S/I_k$. For $s\in S$ there are $c_i\in\kk$ with $s-\sum_ic_ir_i\in I_k\subseteq\Lambda$; hence $S=\Lambda r_1+\dots+\Lambda r_N$ is a finitely generated $\Lambda$-module. Thus $\Lambda$ is Noetherian by the Eakin--Nagata theorem \cite[Theorem~3.7]{Mat}, and $\dim\Lambda=\dim S=3$, since $S$ is integral over $\Lambda$ \cite[Theorem~9.4]{Mat}. If $0\ne c\in I_k$, every $s\in S$ is $sc/c$ with $sc,c\in\Lambda$, so $\Frac\Lambda=\Frac S$ and $\operatorname{rank}_\Lambda S=1$. The ideal $I_k$ is maximal in $\Lambda$ with $\Lambda/I_k=\kk$, and $\m$ is the only maximal ideal of $S$ lying over it, since $\m^N\subseteq I_k$ for some $N$; both residue fields are $\kk$. Every element of $S\smallsetminus\m$ becomes a unit in $S\otimes_\Lambda\Lambda_{I_k}$, so $S\otimes_\Lambda\Lambda_{I_k}=S_\m$, a local domain finite over $\Lambda_{I_k}$. Finally, the extension of the Frobenius power $(I_k\Lambda_{I_k})\frob q$ to $S_\m$ is $I_k\frob qS_\m$. By Fact~\ref{thm:WY} and Remark~\ref{rem:local}, $\eHK(\Lambda_{I_k})=\eHK(I_kS_\m)=\eHK(I_k)$.
\end{proof}

\begin{remark}\label{rem:Lambda}
The domain $\Lambda=\kk+I_k$ is not normal, and neither $\Lambda$ nor $\Lambda_{I_k}$ is F-pure. Indeed, by the proof of Corollary~\ref{cor:local}, $S$ is the normalization of $\Lambda$, and $\Lambda\ne S$. Choose a linear form $x\in S_1\smallsetminus I_k$ (possible because $(I_k)_1$ is spanned by $a$ and $z_1$, while $\dim S_1\ge3$ as $S_1$ embeds the surface $X$) and $0\ne c\in I_k$. Since $I_k$ is $\m$-primary, $x^q\in I_k$ for $q\gg0$. Put $y=cx\in I_k\subseteq\Lambda$. Then $y\notin c\Lambda$, since $x\notin\Lambda$, but $y^q=c^qx^q\in c^q\Lambda=(c\Lambda)\frob q$. So $y$ lies in the Frobenius closure of $c\Lambda$ but not in $c\Lambda$, which is impossible in an F-pure ring. The same argument works in $\Lambda_{I_k}$: if $x=r/s$ with $r\in\Lambda$ and $s=c_0+i$, $c_0\in\kk^\times$, $i\in I_k$, then $c_0x=r-xi\in\Lambda$, a contradiction.
\end{remark}

\begin{remark}\label{rem:any-n}
The proofs above never use that $q$ is a power of $p$: they only use that $\fa\frob q$, $\fb\frob q$, $I_k\frob q$ are generated by the $q$-th powers of the given generators. Moreover, Setups~\ref{setup:geo} and~\ref{setup:aux} and the section ring $S$ make sense over an algebraically closed field of any characteristic, and the same computations apply there. Hence, in any characteristic, for every integer $n\ge1$ and every integer $k>2+2\alpha$, the following formulas for the length hold
\[
\lg\left(\Hm0\bigl(S/(a^n,b^n)\bigr)\right)=f(n),\qquad \lg\left(\Hm0\bigl(S/(a^n,b^n,z_1^n)\bigr)\right)=f(n)+\gamma(n),
\]
\[
\lg\bigl(S/(a^n,b^n,z_1^n,z_2^{kn})\bigr)=k(\lambda-\mu)n^3+f(n)+\gamma(n).
\]
\end{remark}

%======================================================================
\section{Examples}\label{sec:examples}

In this section we apply the results of Section~\ref{sec:rings} to two explicit abelian surfaces. In both cases all data are defined over a prime field $\mathbb F_p$, and the hypotheses are verified by computer.

\subsection{Verifying the hypotheses}\label{ss:verify}
Our abelian surfaces will be products of two smooth plane cubics. The following lemma provides the projective normality required in Setup~\ref{setup:ring}.

\begin{lemma}\label{lem:segre}
Let $E_1=\operatorname{Proj}A_1$ and $E_2=\operatorname{Proj}A_2$ be smooth plane cubics over a field $\kk$, with homogeneous coordinate rings $A_1,A_2$, and let $X=E_1\times E_2$. For $c,d\ge1$ put $\OO(c,d)=\OO_{E_1}(c)\boxtimes\OO_{E_2}(d)$. Then $\OO(c,d)$ is very ample and projectively normal, and its section ring
\[
R\bigl(X,\OO(c,d)\bigr)=\bigoplus_{m\ge0}(A_1)_{cm}\otimes_\kk(A_2)_{dm}
\]
is the Segre product of the Veronese rings $A_1^{(c)}$ and $A_2^{(d)}$.
\end{lemma}

\begin{proof}
A smooth plane cubic is projectively normal, so $H^0(E_i,\OO_{E_i}(m))=(A_i)_m$, and by the K\"unneth formula $H^0(X,\OO(cm,dm))=(A_1)_{cm}\otimes(A_2)_{dm}$. Veronese subrings of a standard graded algebra are standard graded, and so is the Segre product of two standard graded algebras; so the section ring is generated in degree $1$. Very ampleness follows from that of $\OO_{E_1}(c)$ and $\OO_{E_2}(d)$ via the Segre embedding.
\end{proof}

Now let $X$, $L$, $D$ be as in Setup~\ref{setup:geo}, with $L$ projectively normal, all defined over a finite field $\kk_0$, and let $S_0$ be the section ring over $\kk_0$, so that $S=S_0\otimes_{\kk_0}\kk$ with $\kk=\overline{\kk_0}$. Let
\[
J=\bigoplus_{m\ge0}H^0\bigl(X,\OO_X(mL-D)\bigr)\subseteq S
\]
be the saturated ideal of $D$. We are given $a=s_Ds_{D'}\in S_1$ with $D'\in|L-D|$ effective, a section $b=s_{D'}s_G\in S_2$ with $G\in|L+D|$ effective, and $z_1,z_2\in S_1$. The conditions of Setups~\ref{setup:aux} and~\ref{setup:ring} translate into finitely many ideal-theoretic conditions. Note that if $b\in S_2$ is any section with $(a):b\supseteq J$, then $b$ vanishes on $D'$: locally $s_D\,b\in(s_Ds_{D'})$, so $b\in(s_{D'})$. Hence $b=s_{D'}s_G$ for an effective $G\in|L+D|$, and the condition $(a):b=J$ of Lemma~\ref{lem:verify}(i) below also guarantees that $b$ has the required form.

\begin{lemma}\label{lem:verify}
In the situation above:
\begin{enumerate}[label=(\roman*)]
\item $D$ and $G$ have no common component if and only if $(a):b=J$.
\item If (i) holds, then $z_1$ satisfies the condition of Setup~\ref{setup:aux}(c) if and only if $z_1$ is a nonzerodivisor on $S/(a,b)^\sat$.
\item If (i) and (ii) hold, then $z_2$ satisfies the condition of Setup~\ref{setup:ring} if and only if $z_2$ is a nonzerodivisor on $S/(a,b,z_1)^\sat$.
\end{enumerate}
Moreover, colons, saturations and the nonzerodivisor conditions are compatible with the flat extension $S_0\to S$; so it suffices to check (i)--(iii) over $\kk_0$.
\end{lemma}

\begin{proof}
(i) Colon by one element commutes with localization, so the ideal sheaf of $(a):b$ is locally $(s_{D'}s_D:s_{D'}s_G)=(s_D:s_G)$, which equals $\OO_X(-D)$ if and only if $D$ and $G$ have no common component. The ideal $(a)$ is saturated: $\Hm0(S)=\Hm1(S)=0$ by Proposition~\ref{lem:S}(ii), so $S/(a)$ has positive depth. Hence $(a):b$ is saturated too, since $S/((a):b)$ embeds into $S/(a)$ by multiplication by $b$. As $J$ is saturated with ideal sheaf $\OO_X(-D)$, (i) follows from Lemma~\ref{lem:sat}(i): two saturated ideals with the same ideal sheaf coincide.
(ii) A homogeneous element is a nonzerodivisor on $S/I^\sat$ if and only if it lies in no associated prime of $S/I$ other than $\m$. By Lemma~\ref{lem:sat}(ii) and Lemma~\ref{lem:resol} (with $n=1$), this means that $z_1$ does not vanish at the generic points of the components of $D'$, nor at the points of $Z$.
(iii) Similarly, by Lemma~\ref{lem:J}(i) the associated points of $\OO_X/\JJ_1$ are the points of $W$.
The last statement holds because $\kk_0\to\kk$ is flat: colons by finitely generated ideals and saturations commute with flat base change, and so does the injectivity of multiplication by an element.
\end{proof}

In practice we proceed as follows, using Macaulay2 \cite{M2}. The ring $S_0$ is presented as a quotient of a polynomial ring over $\kk_0$, by computing the kernel of the map to the bigraded ring $A_1\otimes_{\kk_0}A_2$ given by the generators of the Segre product (Lemma~\ref{lem:segre}). The ideal of each component of $D$ is written down in the bigraded ring, saturated with respect to the irrelevant ideal $(A_1)_+(A_2)_+$, and pulled back to $S_0$; the intersection of these ideals is $J$. One then checks that $a\in J$ and that $(a):b=J$ (which also shows that $b$ vanishes on $D'$), computes the saturations $(a,b)^\sat$ and $(a,b,z_1)^\sat$, and checks that $((a,b)^\sat:z_1)=(a,b)^\sat$ and $((a,b,z_1)^\sat:z_2)=(a,b,z_1)^\sat$. By Lemma~\ref{lem:verify}, all hypotheses of Setup~\ref{setup:ring} then hold over $\overline{\kk_0}$. The formulas of Section~\ref{sec:rings} then also hold for the ideals of $S_0$ generated by $a,b,z_1,z_2$: since $S=S_0\otimes_{\kk_0}\kk$ is flat over $S_0$ and these ideals are extended from $S_0$, the graded pieces of $S_0/I$ and of $\Hm0(S_0/I)$ have the same dimensions as those of $S/IS$ and $\Hm0(S/IS)$. Similarly, Corollary~\ref{cor:local} and its proof hold verbatim over $\kk_0$, so the local domain $(\kk_0+I_k)_{I_k}$ has the same Hilbert--Kunz multiplicity as $I_k$. The curves and points of Section~\ref{ss:sheaves} can be computed in the same way: the ideal of $D'$ is $(a):J$, that of $G$ is $(b):((a):J)$, that of $Z$ is the saturation of $J+(b):((a):J)$, and that of $W$ is the saturation of $(a,b,z_1)$; a primary decomposition then describes $Z$ and $W$.

%----------------------------------------------------------------------
\subsection{A supersingular example: the square of the Fermat cubic}\label{ss:fermat}

Let $\kk=\mathbb F_2$ and let
\[
A=\kk[x,y,z]/(x^3+y^3+z^3),\qquad E=\operatorname{Proj}A,
\]
be the Fermat cubic, a smooth plane cubic. Let $X=E\times E$, with coordinates $x,y,z$ on the first factor and $u,v,w$ on the second. The $\mathbb F_2$-rational points of $E$ are $P_0=(1:1:0)$, $Q_1=(0:1:1)$ and $Q_2=(1:0:1)$, and $P_0$ is a flex. Let $F_1=\{P_0\}\times E$, $F_2=E\times\{P_0\}$, and let $\Delta\subset X$ be the diagonal. Then
\[
F_1^2=F_2^2=\Delta^2=0,\qquad F_1\cdot F_2=F_1\cdot\Delta=F_2\cdot\Delta=1 .
\]
Let $L=\OO(1,1)\equiv3F_1+3F_2$. By Lemma~\ref{lem:segre}, $L$ is projectively normal, $\lambda=L^2=18$, and
\[
S=\bigoplus_{m\ge0}A_m\otimes_\kk A_m=\kk[s_{ij}:0\le i,j\le2]/K,\qquad s_{ij}\mapsto x_i\otimes u_j ,
\]
where $(x_0,x_1,x_2)=(x,y,z)$ and $(u_0,u_1,u_2)=(u,v,w)$; the ideal $K$ is generated by the $2\times2$ minors of the matrix $(s_{ij})$ and by the cubics $\sum_is_{ij}s_{ik}s_{il}$ and $\sum_js_{ij}s_{kj}s_{lj}$.

Let $D=\Delta+F_1$. Then $\mu=L\cdot D=9$, $\nu=D^2=2$ and $\delta=81-36=45$. Since $(L-D)^2=2>0$ and $L\cdot(L-D)=9>0$, the divisor $L-D$ is ample by Lemma~\ref{lem:pos}(iii), and $45$ is not a square; so \ref{star} holds. Here
\[
\chi_\pm(t)=9t^2\pm9t+1,\qquad \alpha=\frac{3-\sqrt5}{6}\approx0.127,\qquad \beta=\frac{3+\sqrt5}{6}=1-\alpha\approx0.873 ,
\]
so $1-\beta=\alpha$, and $k\ge3$ is allowed in Theorem~\ref{thm:HK} since $\alpha<\frac12$. The functions of Section~\ref{ss:counts} are
\begin{equation}\label{eq:phic1}
\begin{gathered}
\varphi(t)=-9t^2+9t-1\quad\text{for }\alpha\le t\le\beta,\ \text{and }0\text{ otherwise},\\
c(t)=\begin{cases}
9t^2+9t+1,& -\alpha\le t\le 0,\\
9t+1,& 0\le t\le \alpha,\\
9t(2-t),& \alpha\le t\le 1+\alpha,\\
19-9t,& 1+\alpha\le t\le 2,\\
9t^2-45t+55,& 2\le t\le 2+\alpha,
\end{cases}
\end{gathered}
\end{equation}
and $c$ vanishes elsewhere.

Let $\iota\colon E\to E$, $(x:y:z)\mapsto(y:x:z)$. Since $P_0$ is a flex, $\iota(P)$ is the third point of $E$ on the line through $P$ and $P_0$, so $\iota$ is the inversion $P\mapsto-P$ for the group law with origin $P_0$. Let $\Gamma_\iota\subset X$ be its graph.

\begin{lemma}\label{lem:divA1}
The form $a=(x+y)w+z(u+v)\in S_1$ has $\operatorname{div}(a)=\Delta+F_1+F_2+\Gamma_\iota$. Hence $\operatorname{div}(a)=D+D'$ with $D'=F_2+\Gamma_\iota\in|L-D|$.
\end{lemma}

\begin{proof}
The form $a$ vanishes on $\Delta$ (where $(u:v:w)=(x:y:z)$), on $F_1$ (where $x+y=z=0$), on $F_2$ (where $u+v=w=0$) and on $\Gamma_\iota$ (where $(u:v:w)=(y:x:z)$). These are four distinct integral curves of $L$-degrees $6,3,3,6$; for the graph of an automorphism, $L$ restricts to $\OO_E(1)\otimes\iota^*\OO_E(1)$, of degree $6$. So $\operatorname{div}(a)-(\Delta+F_1+F_2+\Gamma_\iota)$ is effective of $L$-degree $L^2-18=0$, hence zero.
\end{proof}

Since $h^0(L-D)=\frac12(L-D)^2=1$, the form $a$ is unique up to a scalar. In the variables of $S$ we take
\begin{equation}\label{eq:forms1}
\begin{aligned}
a&=s_{02}+s_{12}+s_{20}+s_{21},\\
b&=s_{10}^2+s_{00}s_{11}+s_{01}s_{11}+s_{11}^2+s_{10}s_{12}+s_{11}s_{12}+s_{12}^2+s_{00}s_{20}+s_{10}s_{20}\\
&\qquad+s_{00}s_{21}+s_{11}s_{21}+s_{10}s_{22}+s_{20}s_{22},\\
z_1&=s_{01}+s_{10}+s_{20}+s_{21},\qquad z_2=s_{01}+s_{02}+s_{12}+s_{21}.
\end{aligned}
\end{equation}
Following Section~\ref{ss:verify}, one verifies that $(a):b=J$, so that $b$ vanishes on $D'$ and $\operatorname{div}(b)=D'+G$ with $G\in|L+D|$ having no component in common with $D$, and that $z_1,z_2$ satisfy the conditions of Setups~\ref{setup:aux} and~\ref{setup:ring}. We have $\lambda-\mu=9$, $\mu+\nu=11$ and $\frac{2\delta^{3/2}}{3\lambda^2}=\frac{45^{3/2}}{486}=\frac{5\sqrt5}{18}$.

\begin{theorem}\label{thm:ex1}
Let $S$ be the section ring of $\OO(1,1)$ on the square of the Fermat cubic over $\mathbb F_2$, and $a,b,z_1,z_2$ as in \eqref{eq:forms1}. Then $S$ is a normal domain of dimension $3$ which is not F-injective. For every $q=2^e$ and every integer $k\ge3$,
\[
\gHK\bigl((a,b),q\bigr)=\sum_{\alpha q<j<\beta q}\bigl(-9j^2+9jq-q^2\bigr),\qquad
\HK\bigl((a,b,z_1,z_2^k),q\bigr)=9k\,q^3+f(q)+\gamma(q),
\]
where $f(q)=\sum_jq^2\varphi(j/q)$ and $\gamma(q)=\sum_jq^2c(j/q)$, with $\varphi$ and $c$ as in \eqref{eq:phic1}. In particular
\[
\egHK(a,b)=\frac{5\sqrt5}{18},\qquad \eHK(a,b,z_1,z_2^k)=9k+11+\frac{5\sqrt5}{9},
\]
and, for $I_k=(a,b,z_1,z_2^k)$ and $\Lambda=\mathbb F_2+I_k$, the local domain $\Lambda_{I_k}$ has the same Hilbert--Kunz multiplicity; for $k=3$ this is $38+\frac59\sqrt5$.
\end{theorem}

\begin{proof}
By Proposition~\ref{lem:S}, the section ring over $\overline{\mathbb F}_2$ is a normal domain of dimension $3$, and normality descends to $\mathbb F_2$ because $S_{\mathbb F_2}\to S_{\overline{\mathbb F}_2}$ is faithfully flat. The Frobenius of $S$ acts on $\Hm2(S)_0\cong H^1(X,\OO_X)\cong H^1(E,\OO_E)^{\oplus2}$ (Proposition~\ref{lem:S}(ii) and the K\"unneth formula) as the Frobenius $F^*$ of $E$ on each summand. Since the coefficient of $xyz$ in $x^3+y^3+z^3$ vanishes, $E$ is supersingular by the Hasse invariant criterion \cite[Prop.~IV.4.21]{Har}, i.e.\ $F^*=0$ on $H^1(E,\OO_E)$; so $S$ is not F-injective. Here we may compute over $\mathbb F_2$, since local cohomology and the cohomology of $\OO_X$ commute with the flat extension $\mathbb F_2\to\overline{\mathbb F}_2$. The formulas follow from Section~\ref{ss:verify}, Theorems~\ref{thm:gHK} and~\ref{thm:HK}, and Corollary~\ref{cor:local}.
\end{proof}

\begin{remark}[a hypersurface]\label{rem:hyper}
Let $k=3$ and let $T=\mathbb F_2[a,z_1,b,z_2^3]\subseteq S$, graded with $a,z_1,b,z_2^3$ in degrees $1,1,2,3$. Since $I_3$ is $\m$-primary, $S$ is finite over $T$ by graded Nakayama, and the maximal ideal $\n=(a,z_1,b,z_2^3)$ of $T$ extends to $I_3$. A computer calculation shows that $\Frac T=\Frac S$ and that $T\cong\mathbb F_2[X_1,X_2,X_3,X_4]/(g)$, where $\deg X_1=\deg X_2=1$, $\deg X_3=2$, $\deg X_4=3$, and $g$ is a weighted homogeneous polynomial of degree $108$ with $12748$ terms. As in the proof of Corollary~\ref{cor:local}, Fact~\ref{thm:WY} gives
\[
\eHK(T_\n)=\eHK(I_3)=38+\tfrac59\sqrt5 .
\]
Thus $T_\n$ is an explicit three-dimensional hypersurface over $\mathbb F_2$ with irrational Hilbert--Kunz multiplicity.
\end{remark}

\begin{remark}[the points $Z$ and $W$]\label{rem:pts1}
Let $\zeta\in\mathbb F_4$ with $\zeta^2+\zeta+1=0$. A primary decomposition as in Section~\ref{ss:verify} gives:
\begin{itemize}
\item $Z=D\cap G$, of length $\mu+\nu=11$: the points $(P_0,(\zeta:0:1))$ and $(P_0,(\zeta^2:0:1))$, $(Q_2,Q_2)$, and a Galois orbit of three points defined over $\mathbb F_8$, all of multiplicity~$1$; the point $(P_0,Q_1)$ of multiplicity~$2$; and $(Q_1,Q_1)$ of multiplicity~$3$.
\item $W=D'\cap H_1$, of length $\lambda-\mu=9$: the point $(P_0,P_0)$ of multiplicity~$7$, and the reduced points $(Q_1,Q_2)$ and $(Q_2,Q_1)$.
\end{itemize}
Notice that neither $Z$ nor $W$ is reduced.%; this does not matter, since only the conditions of Setups~\ref{setup:aux} and~\ref{setup:ring} are used.
\end{remark}

\begin{remark}[other characteristics]\label{rem:otherp1}
The construction works over any field of characteristic $p\ne3$, with $P_0=(1:-1:0)$ and $a=(x+y)w-z(u+v)$; Lemma~\ref{lem:divA1} and its proof hold verbatim. Over an infinite field, general choices of $b\in S_2$ vanishing on $D'$ and of $z_1,z_2\in S_1$ satisfy the hypotheses by Lemma~\ref{lem:data}, so the same values $\frac{5\sqrt5}{18}$ and $9k+11+\frac59\sqrt5$ are obtained. The Fermat cubic is ordinary if and only if $p\equiv1\pmod3$: the coefficient of $(xyz)^{p-1}$ in $(x^3+y^3+z^3)^{p-1}$ is the multinomial coefficient $\binom{p-1}{\frac{p-1}3,\frac{p-1}3,\frac{p-1}3}\not\equiv0$ if $3\mid p-1$, and $0$ otherwise. By Proposition~\ref{prop:F}, $S$ is F-split if $p\equiv1\pmod3$ and not F-injective if $p\equiv2\pmod3$.
\end{remark}

\begin{remark}[another polarization]\label{rem:sqrt2}
With $L=\OO(1,1)$ one checks that the method gives no irrationality other than $\sqrt5$. %Indeed $L\equiv3(F_1+F_2)$, so $\mu=L\cdot D\in3\mathbb Z$; condition \ref{star} forces $0<\mu<18$ and $(L-D)^2=18-2\mu+\nu>0$, with $\nu\ge0$ even and $\delta=\mu^2-18\nu\ge0$, and running through $\mu\in\{3,6,9,12,15\}$ one finds $\delta\in\{0,9,36,45\}$. 
Changing the polarization gives other values. For instance, over a field of characteristic $p\ne3$ take $L=\OO(1,2)\equiv3F_1+6F_2$, whose section ring is the Segre product of $A$ with its second Veronese ring (on $18$ generators), and $D=\Delta+F_2$. Then $(\lambda,\mu,\nu)=(36,12,2)$, $\delta=72$, $(L-D)^2=14$ and $L\cdot(L-D)=24$, so \ref{star} holds, and $\alpha=\frac{2-\sqrt2}6$.
% One can take $a=(xv-yu)\,w$, whose divisor is $D+D'$ with $D'=\Gamma_\sigma+\Gamma_{\sigma^2}+E\times\{P_1\}+E\times\{P_2\}$, where $\zeta$ is a primitive cube root of unity, $\sigma(x:y:z)=(x:y:\zeta z)$ and $P_i=(1:-\zeta^i:0)$, and $b=(z^2u^2+xzuw+x^2w^2)(u^2-uv+v^2)$, together with suitable $z_1,z_2$ (for instance $z_1=xu^2+yvw$ and $z_2=(x+y)u^2$ when $p=2$). The results of Section~\ref{sec:rings} give
For suitable choices of $a,b,z_1,z_2$, one obtains
\[
\egHK(a,b)=\frac{2\sqrt2}{9},\qquad \eHK(a,b,z_1,z_2^k)=24k+14+\frac{4\sqrt2}{9}\quad(k\ge3).
\]
\end{remark}

%----------------------------------------------------------------------
\subsection{An ordinary example: a product of 2-isogenous elliptic curves}\label{ss:isog}

Let $\kk=\mathbb F_5$, and let
\[
E_1=V(y^2z-x^3-xz^2),\qquad E_2=V(v^2w-u^3+4uw^2),
\]
be two smooth plane cubics with coordinate rings $A_1=\kk[x,y,z]/(y^2z-x^3-xz^2)$ and $A_2=\kk[u,v,w]/(v^2w-u^3+4uw^2)$, and origin $O=(0:1:0)$. The morphism
\[
\phi\colon E_1\to E_2,\qquad (x:y:z)\mapsto\bigl(y^2z:\ y(z^2-x^2):\ x^2z\bigr),
\]
is the classical $2$-isogeny from $y^2=x^3+x$ to $y^2=x^3-4x$, with kernel $\{O,T\}$, $T=(0:0:1)$ \cite[III.4.5]{Sil}. Let $X=E_1\times E_2$, $F_1=\{O\}\times E_2$, $F_2=E_1\times\{O\}$, and let $\Gamma\subset X$ be the graph of $\phi$. Since $\Gamma\cong E_1$, adjunction gives $\Gamma^2=0$; moreover $\Gamma\cdot F_1=1$ and $\Gamma\cdot F_2=\deg\phi=2$. Both curves have $j$-invariant $1728$.

Let $L=\OO(2,1)=\OO_{E_1}(2)\boxtimes\OO_{E_2}(1)\equiv6F_1+3F_2$. By Lemma~\ref{lem:segre}, $L$ is projectively normal, and
\[
S=\bigoplus_{m\ge0}(A_1)_{2m}\otimes(A_2)_m
\]
is the Segre product of the second Veronese ring of $A_1$ with $A_2$. It is generated by the $18$ elements $s_{\theta,j}=\theta\otimes j$, where $\theta$ runs through $x^2,xy,xz,y^2,yz,z^2$ and $j$ through $u,v,w$; its multiplicity is $\lambda=L^2=36$.

Let $D=\Gamma+F_1$. Then $L\cdot\Gamma=6+3\cdot2=12$, $L\cdot F_1=3$, and
\[
\mu=15,\qquad\nu=2\,\Gamma\cdot F_1=2,\qquad\delta=225-72=153=9\cdot17 .
\]
Since $(L-D)^2=8>0$ and $L\cdot(L-D)=21>0$, the divisor $L-D$ is ample, and $153$ is not a square; so \ref{star} holds. Here
\[
\chi_\pm(t)=18t^2\pm15t+1,\qquad\alpha=\frac{5-\sqrt{17}}{12}\approx0.073,\qquad\beta=\frac{5+\sqrt{17}}{12}\approx0.760,
\]
so $k\ge3$ is allowed, and
\begin{equation}\label{eq:phic3}
\begin{gathered}
\varphi(t)=-18t^2+15t-1\quad\text{for }\alpha\le t\le\beta,\ \text{and }0\text{ otherwise},\\
c(t)=\begin{cases}
18t^2+15t+1,& -\alpha\le t\le 0,\\
15t+1,& 0\le t\le 1-\beta,\\
15-18(t-1)^2,& 1-\beta\le t\le 1+\alpha,\\
31-15t,& 1+\alpha\le t\le 2,\\
18t^2-87t+103,& 2\le t\le 2+\alpha,
\end{cases}
\end{gathered}
\end{equation}
and $c$ vanishes elsewhere. Let $-\phi$ be the composition of $\phi$ with the inversion of $E_2$, i.e.\ $(x:y:z)\mapsto(y^2z:-y(z^2-x^2):x^2z)$, and $\Gamma_{\pm\phi}$ the graphs, so $\Gamma=\Gamma_\phi$.

\begin{lemma}\label{lem:divA3}
The form $a=xzu-(x^2+z^2)w\in S_1$ has $\operatorname{div}(a)=\Gamma_\phi+\Gamma_{-\phi}+2F_1+F_2$. Hence $\operatorname{div}(a)=D+D'$ with $D'=F_1+F_2+\Gamma_{-\phi}$.
\end{lemma}

\begin{proof}
The form $a$ does not involve $v$, and $\pm\phi$ have the same $u$- and $w$-coordinates; substituting $u=y^2z$, $w=x^2z$ gives $xz\,(y^2z-x^3-xz^2)$, so $a$ vanishes on $\Gamma_{\pm\phi}$. It vanishes on $F_2$, where $u=w=0$. Along $F_1$, use the local parameter $t=x/y$ of $E_1$ at $O$; then $z/y=t^3+\cdots$, and $a/y^2=t^4u-(t^2+t^6+\cdots)w$ vanishes to order exactly $2$ at a general point of $F_1$. The $L$-degrees are $L\cdot\Gamma_{\pm\phi}=12$, $L\cdot F_1=3$ and $L\cdot F_2=6$, and $12+12+2\cdot3+6=36=L^2$; so $\operatorname{div}(a)$ has no further components.
\end{proof}

Note that $D'$ and $D$ share the component $F_1$; this is allowed in Setup~\ref{setup:aux}. In the variables of $S$ we take
\begin{equation}\label{eq:forms3}
\begin{aligned}
a&=s_{xz,u}-s_{x^2,w}-s_{z^2,w},\\
b&=s_{xy,w}s_{y^2,w}-s_{y^2,u}s_{z^2,v}-2\,s_{yz,w}s_{z^2,w}+s_{z^2,v}s_{z^2,w},\\
z_1&=s_{y^2,v}+s_{z^2,v}=(y^2+z^2)v,\qquad z_2=s_{x^2,v}+s_{x^2,w}+s_{y^2,w}=x^2(v+w)+y^2w .
\end{aligned}
\end{equation}
Following Section~\ref{ss:verify}, one verifies that these satisfy all hypotheses of Setups~\ref{setup:aux} and~\ref{setup:ring}. We have $\lambda-\mu=21$, $\mu+\nu=17$ and $\frac{2\delta^{3/2}}{3\lambda^2}=\frac{2\cdot153\cdot3\sqrt{17}}{3888}=\frac{17\sqrt{17}}{72}$.

\begin{theorem}\label{thm:ex3}
Let $S$ be the section ring of $\OO(2,1)$ on $E_1\times E_2$ over $\mathbb F_5$, and $a,b,z_1,z_2$ as in \eqref{eq:forms3}. Then $S$ is an F-split normal domain of dimension $3$ which is not F-rational. For every $q=5^e$ and every integer $k\ge3$,
\[
\gHK\bigl((a,b),q\bigr)=\sum_{\alpha q<j<\beta q}\bigl(-18j^2+15jq-q^2\bigr),\qquad
\HK\bigl((a,b,z_1,z_2^k),q\bigr)=21k\,q^3+f(q)+\gamma(q),
\]
where $f(q)=\sum_jq^2\varphi(j/q)$ and $\gamma(q)=\sum_jq^2c(j/q)$, with $\varphi$ and $c$ as in \eqref{eq:phic3}.
In particular
\[
\egHK(a,b)=\frac{17\sqrt{17}}{72},\qquad\eHK(a,b,z_1,z_2^k)=21k+17+\frac{17\sqrt{17}}{36},
\]
and, for $I_k=(a,b,z_1,z_2^k)$ and $\Lambda=\mathbb F_5+I_k$, the local domain $\Lambda_{I_k}$ has the same Hilbert--Kunz multiplicity; for $k=3$ this is $80+\frac{17}{36}\sqrt{17}$.
\end{theorem}

\begin{proof}
By the Hasse invariant criterion \cite[Prop.~IV.4.21]{Har}, $E_1$ is ordinary. Hence $E_2$, which is isogenous to $E_1$, and $X$ are ordinary. By Proposition~\ref{prop:F}, the section ring over $\overline{\mathbb F}_5$ is an F-split normal domain of dimension $3$ which is not F-rational. F-splitting descends to $\mathbb F_5$, because $S_{\mathbb F_5}\to S_{\overline{\mathbb F}_5}$ is faithfully flat, hence pure, and $S_{\mathbb F_5}$ is F-finite; normality and the failure of F-rationality (via the failure of the Cohen--Macaulay property) descend as well. The formulas follow from Section~\ref{ss:verify}, Theorems~\ref{thm:gHK} and~\ref{thm:HK}, and Corollary~\ref{cor:local}.
\end{proof}

\begin{remark}[the points $Z$ and $W$]\label{rem:pts3}
A primary decomposition as in Section~\ref{ss:verify} gives:
\begin{itemize}
\item $Z=D\cap G$, of length $\mu+\nu=17$: the point $(O,O)$ of multiplicity $8$, the point $(T,O)$ of multiplicity $5$, and a Galois orbit of four reduced points defined over $\mathbb F_{5^4}$.
\item $W=D'\cap H_1$, of length $\lambda-\mu=21$, reduced: on $F_1$, the three points $(O,P)$ with $P$ a nonzero $2$-torsion point of $E_2$; on $F_2$, six points forming two Galois orbits of size $3$; on $\Gamma_{-\phi}$, twelve points, namely $((\pm2:0:1),T')$ with $T'=(0:0:1)\in E_2$, two conjugate pairs over $\mathbb F_{25}$ and two Galois orbits of size $3$.
\end{itemize}
\end{remark}

\begin{remark}[other characteristics]\label{rem:otherp3}
The construction works over any field of characteristic $p\ne2$; Lemma~\ref{lem:divA3} and its proof hold verbatim, and over an infinite field general choices of $b,z_1,z_2$ give the same values. Notice that 
by the Hasse invariant criterion, $E_1$ is ordinary if and only if $p\equiv1\pmod4$. Over $\overline{\mathbb F}_p$, $X$ is isomorphic to $E_1\times E_1$, as both curves have $j=1728$. For $p=5$ this surface is not isogenous to the square of the Fermat cubic over $\overline{\mathbb F}_5$, since the former is ordinary while the latter is supersingular, as $5\equiv2\pmod3$ (Remark~\ref{rem:otherp1}). By Remark~\ref{rem:Lambda}, the local domains $\Lambda_{I_k}$ are never F-pure.
\end{remark}

	%----------------------

%BIBLIOGRAPHY
%-------------------------------------------------------------------------------------------

\bibliographystyle{amsalpha}
\bibliography{references}

\end{document}